\documentclass[11pt,letterpaper,reqno]{amsart}
\usepackage[margin=1in,headheight=15pt,headsep=16pt,footskip=26pt]{geometry}
\usepackage{amssymb,mathtools,mathpazo,microtype,xcolor,tikz,needspace}
\definecolor{link}{HTML}{005C60}
\usepackage[colorlinks=true,linkcolor=link,citecolor=link,urlcolor=link,pdfauthor={Matthew Baker},pdftitle={Revisiting the tropical Riemann--Roch theorem}]{hyperref}
\newtheorem{theorem}{Theorem}[section]
\newtheorem{prop}[theorem]{Proposition}
\newtheorem{lemma}[theorem]{Lemma}
\theoremstyle{definition}
\newtheorem{definition}[theorem]{Definition}
\newtheorem{example}[theorem]{Example}

\newcommand{\ev}{\operatorname{ev}}
\newcommand{\Res}{\operatorname{Res}}
\newcommand{\Tr}{\operatorname{Tr}}
\newcommand{\zero}{\mathbf{0}}
\DeclareMathOperator{\val}{val}
\newcommand{\Z}{\mathbb Z}
\newcommand{\R}{\mathbb R}
\newcommand{\G}{\Gamma}
\newcommand{\arx}[1]{\href{https://arxiv.org/abs/#1}{\mbox{arXiv:#1}}}
\newcommand{\dv}{\operatorname{div}}
\newcommand{\supp}{\operatorname{supp}}
\newcommand{\T}{\mathbb T}
\newcommand{\ceil}[1]{\left\lceil #1\right\rceil}
\newcommand{\x}{\odot}
\newcommand{\ED}{\operatorname{e\text{-}dim}}

\title[Revisiting the tropical Riemann--Roch theorem]{Revisiting the tropical Riemann--Roch theorem}
\author{Matthew Baker}
\date{December 29, 2026}

\begin{document}

\begin{abstract}
In 2007, the author and Norine asked whether the Riemann--Roch
formula for graphs could be interpreted as the computation of an
Euler characteristic, and whether there is an analogue of Serre
duality for graphs. We give a positive answer to both questions
for metric graphs.

We define the \emph{evaluation dimension} of a tropical module of
functions by asking how many pointwise inequalities imply all the
others. For a divisor $D$ on a metric graph of genus $g$, we prove
that the evaluation dimension $h^0(D)$ of the module $H^0(D)$ of
global sections is $r(D)+1$. We construct $H^1(D)$ using a tropical
analogue of principal parts and prove a tropical Serre duality
theorem in which multiplication followed by trace gives a perfect
pairing between $H^1(D)$ and $H^0(K-D)$. Defining $h^1(D)$ to be
the evaluation dimension of the dual of $H^1(D)$, we obtain
$h^1(D)=h^0(K-D)$.

By computing $h^0(D)$ and $h^1(D)$ simultaneously, we obtain a
new proof of the tropical Riemann--Roch formula
$h^0(D)-h^1(D)=\deg D+1-g$.
\end{abstract}
\maketitle

\begingroup
\makeatletter
\small
\vspace{-1.6\baselineskip}
\setlength{\baselineskip}{10.35pt}
\advance\hsize by -3pc
\let\printcontentsline\contentsline
\def\introentry\tocsubsection#1#2#3#4#5{%
  \in@{Formalization in Lean}{#3}%
  \ifin@\printcontentsline{subsection}{\hspace*{2.5em}#3}{#4}{#5}\fi
  \in@{The origins of this paper}{#3}%
  \ifin@\printcontentsline{subsection}{\hspace*{2.5em}#3.}{#4}{#5}\fi}
\renewcommand{\contentsline}[4]{%
  \in@{subsection}{#1}%
  \ifin@\in@{section*}{#4}\fi
  \ifin@\introentry#2{#3}{#4}\else\printcontentsline{#1}{#2}{#3}{#4}\fi}
\renewcommand{\l@section}{\@tocline{1}{1.5pt}{3pc}{}{\bfseries}}
\renewcommand{\l@subsection}{\@tocline{2}{0pt}{4.5pc}{3pc}{}}
\tableofcontents\par\removelastskip
\makeatother
\endgroup
\clearpage

\section{Introduction}\label{sec:intro}

Let $D$ be a divisor on a compact connected Riemann surface $X$, and let
$L(D)$ denote the complex vector space of meromorphic functions $f$
on $X$ for which $\dv f+D\ge0$, together with the zero function.
We write $(p)$ for the divisor consisting of a single point $p$ with
multiplicity one, and $D(p)$ for the coefficient of $(p)$ in $D$.
One way of computing the dimension of $L(D)$ is to use the formula
\begin{equation}\label{eq:dimLD}
             \dim L(D)=\min\{\deg E:E\ge0,\ L(D-E)=0\}.
\end{equation}
Indeed, viewing the elements of $L(D)$ as global sections of
$\mathcal O_X(D)$, we see that $L(D-(p))$ is the kernel of evaluation
at $p$. Thus the dimension drops by at most one, and by exactly one
if we choose $p$ where a given nonzero section does not vanish.
Iterating this argument gives \eqref{eq:dimLD}.

The condition $L(D-E)=0$ means that $D-E$ is not linearly equivalent
to any effective divisor. In this form, the right-hand side of
\eqref{eq:dimLD} makes sense on a metric graph $\G$ and is equal to
$r(D)+1$, where $r(D)$ is the Baker--Norine rank of $D$ (see \eqref{eq:test}).
But how should we interpret the left-hand side of \eqref{eq:dimLD} in the setting
of metric graphs (or, as they are sometimes called, tropical curves)?

This question is closely related to one raised by the author and
Norine in \cite[\S5.2, Question~2]{BN}. The Riemann--Roch theorem
for metric graphs \cite{GK,MZ} asserts that
\begin{equation}\label{eq:rr}
                 r(D)-r(K-D)=\deg D+1-g,
\end{equation}
where $g$ is the genus and $K$ is the canonical divisor of $\G$.
Can we interpret the left-hand side of \eqref{eq:rr} as an Euler characteristic?
In particular, is there an analogue of Serre duality?

The goal of this paper is to answer these questions. 

\subsection*{Conventions} Throughout the paper, a \emph{metric graph} is compact, connected,
and of positive total length. Our conventions concerning divisors
and rational functions are recalled in \S\ref{sec:graphs}.

\subsection{How many inequalities imply all the others?}
Let $V$ be an $n$-dimensional vector space of functions from a set
$X$ to a field $k$. Consider the linear equations in the unknown $f\in V$
\[
                         f(x)=0\qquad(x\in X).
\]
How many of these equations does it take to imply all the others?
The answer, as one sees easily, is $n$. Indeed, the evaluations span $V^\vee$ since
their common kernel is trivial. We can therefore choose a basis
from among them, and fewer than $n$ homogeneous linear equations
always have a nonzero solution if $n>0$.

Consider now the tropical analogue of $L(D)$,
\[
 H^0(D)=R(D)=\{f\text{ rational on }\G:D+\dv f\ge0\}
                  \cup\{\infty\}.
\]
We call the elements of $H^0(D)$ \emph{global sections} of $D$, or
simply \emph{sections} when there is no danger of confusion. A section
other than the zero section $\infty$ is called a \emph{finite section}.

Here a \emph{rational function} on $\G$ is a continuous piecewise linear
function with integral slopes, and $(\dv f)(x)$ is minus the
sum of the outgoing slopes at $x$. With this convention, $R(D)$ is
closed under pointwise minimum and addition of real constants, so
it is a module over the tropical semifield $\T=(\R\cup\{\infty\},\min,+)$.

What happens if we ask the same question (``How many of these equations does it take to imply all the others?'')
about $R(D)$? The zero element of $\T$ is $\infty$, and $f(x)=\infty$ at a single point already
implies $f=\infty$ everywhere. The condition $f(x)=0$ in the
ordinary sense just normalizes a finite section by an additive
constant, and in any case it gives the wrong answer. On $[0,1]$, the finite
sections of the zero divisor are constant, whereas those of the
linearly equivalent divisor $(1)-(0)$ are $t\mapsto c-t$.
One equation suffices in the first case. In the second it takes two,
and then only because they are inconsistent.

There is another way to write the equation $b=0$ over a field, however.
For any fixed $a$, we can write $b=0$ as $a+b=a$. Replacing addition by
minimum gives $\min(a,b)=a$, i.e., $b\ge a$. Thus we are led to
fix a finite section $u$ and ask how many of the inequalities
\[
                         f(x)\ge u(x)\qquad(x\in\G)
\]
imply all the others.

There is still a small catch. If we choose a point $p$ first and take
$u$ to be the least section with $u(p)=0$, then a single
inequality suffices. Indeed, if $f(p)\ge0$ then $\min(f,u)$
takes the value $0$ at $p$ and hence equals $u$.
For $R(D)\ne\{\infty\}$, such a section exists by
Lemma~\ref{lem:normal} applied to evaluation at $p$.
We would therefore like to be able to move the points, keeping $u$ fixed.

\begin{definition}\label{def:edim}
Let $M$ be a nonzero tropical module of real-valued functions on
$\G$, with the zero section $\infty$ adjoined. The
\emph{evaluation dimension} $\ED M$ is the least positive integer $k$ for
which there is a finite $u\in M$ with the following property.
Given any finite set $A\subset\G$, there are distinct points
$p_1,\ldots,p_k$ outside $A$ such that, for every $f\in M$,
\begin{equation}\label{eq:implication}
 \boxed{\quad f(p_i)\ge u(p_i)\quad(1\le i\le k)
                    \quad\Longrightarrow\quad f\ge u\text{ on }\G.\quad}
\end{equation}
If no such $k$ exists, we put $\ED M=+\infty$. We set
$\ED\{\infty\}=0$ and $h^0(D)=\ED H^0(D)$, and use the convention
$\min\varnothing=+\infty$.
\end{definition}

Equivalently, $u$ must be the \emph{least} section having its
prescribed values at $p_1,\ldots,p_k$.
(Apply the same argument with $\min(f,u)$ as above.)
When $M\subseteq R(D)$, it suffices to consider the single
exceptional set $A=\supp(D+\dv u)$ (see the end of
\S\ref{sec:selection}).

We call a tropical module $M$ with a specified linear embedding
$M\hookrightarrow\T^\G$ an \emph{evaluation module} on $\G$ if
every nonzero element is finite everywhere. We identify $M$ with
its image. An isomorphism of evaluation modules on $\G$
is a linear isomorphism $\varphi$ which preserves evaluations up
to scaling, i.e., for some $c\colon\G\to\R$ we have
\[
                  \varphi(f)(x)=f(x)+c(x)
                       \qquad (x\in\G,\ f\in M).
\]
Adding $c(x)$ to both sides of an inequality at $x$ does not
affect it, so isomorphic evaluation modules have the same
evaluation dimension.

\begin{figure}[ht]
\centering
\begin{tikzpicture}[x=1cm,y=1cm,baseline=(current bounding box.center),
    every node/.style={font=\small},line cap=round]
  \foreach \a in {0,5.4}{
    \draw[line width=.85pt] (\a,0) -- ++(3.05,0);
    \fill (\a,0) circle (2.05pt) node[below=2pt] {$p$};
    \fill (\a+3.05,0) circle (2.05pt) node[below=2pt,xshift=-4pt] {$q$};
    \node[above=1pt] at (\a+1.525,0) {$I$};
  }
  \draw[line width=.85pt] (9.12,0) circle (.67);
  \node at (9.12,0) {$C$};
\end{tikzpicture}
\caption{The interval $I$ and the graph $\G=I\cup_q C$.
On both graphs the divisor $D$ consists of a single chip at $p$.}
\label{fig:tail}
\end{figure}
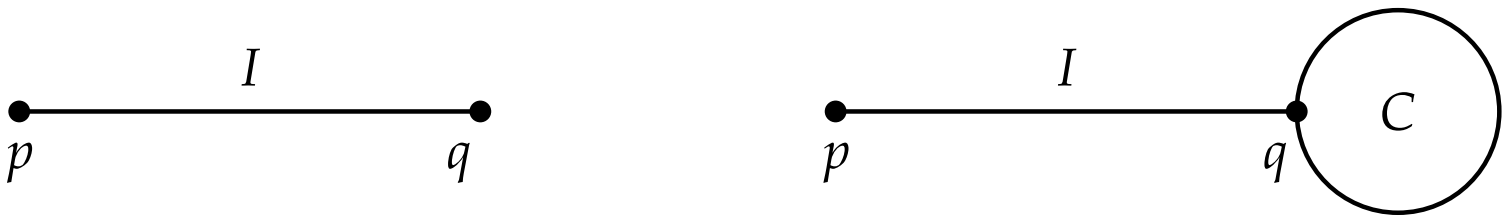

Why remember the evaluations? As Yoshitomi \cite[Example~6.5]{Y}
observed, the abstract tropical module $R(D)$ does not determine
$r(D)$. For example, attach a circle to one end of an interval $I$
and put $D=(p)$ at the other end (Figure~\ref{fig:tail}).
Restriction to $I$ and constant extension over the circle give
inverse isomorphisms of tropical modules. Yet $r_I(D)=1$ and
$r_\G(D)=0$. As we will see in Example~\ref{ex:lollipop}, the
evaluation dimension drops from two to one when we attach the circle.

\Needspace{12\baselineskip}
\subsection{Principal parts and duality}
At finitely many points of a compact Riemann surface $X$, choose
local coordinates and prescribe the terms of negative degree in a
Laurent expansion. Is there a meromorphic function with these
\emph{principal parts} and no other
poles? In general the answer is no. For example, a meromorphic function
$f$ on $\mathbb C/\Lambda$ with a single pole and principal part $1/z$
at the origin would violate the residue theorem applied to $f\,dz$.

For a line bundle $L$, one can ask the same question about meromorphic
sections, using local trivializations. The space of finite collections
of principal parts modulo those coming from a single global
meromorphic section can be identified with $H^1(X,L)$. The kernel
of the principal parts map is $H^0(X,L)$. Serre duality
identifies the dual of the obstruction space $H^1(X,L)$ with
$H^0(X,\Omega_X^1\otimes L^{-1})$, the space of holomorphic
differentials twisted by $L^{-1}$.
For $L=\mathcal O_X(D)$, the classical Riemann--Roch formula reads
\[
        \dim H^0(X,L)-\dim H^1(X,L)=\deg D+1-g(X).
\]

In \S\ref{sec:duality}, we construct a tropical module $H^1(D)$
generated by a single \emph{point class} $e_x^D$ for each $x\in\G$.
The relations come from simple poles at the centers of stars
(one segment in each outgoing direction). The canonical divisor
enters when we ask which assignments of scalars to the point
classes respect these relations.
In Appendix~\ref{sec:localpp}, we explain how to recover $H^0(D)$ and
$H^1(D)$ from a construction analogous to the kernel and cokernel of 
the classical principal parts map.

Write $M^\vee=\operatorname{Hom}_\T(M,\T)$ for the dual of a
tropical module. Since the point classes generate $H^1(D)$, we
have a natural embedding
\[
       H^1(D)^\vee\hookrightarrow\T^\G,\qquad
       \lambda\longmapsto \bigl(x\mapsto\lambda(e_x^D)\bigr).
\]
This makes $H^1(D)^\vee$ an evaluation module, as we shall see.
Put $h^1(D)=\ED(H^1(D)^\vee)$.

We use $\oplus$ and $\odot$ for tropical addition and scalar
multiplication. In particular, $0$ is the \emph{multiplicative
identity} of $\T$. We write $\zero$ for the additive identity of
a tropical module. In $\T$ this is $\infty$, and in a module of
functions it is the constant function $\infty$.

\Needspace{16\baselineskip}
\begin{theorem}\label{thm:main}
For every divisor $D$ on a metric graph $\G$ we have
$h^0(D)=r(D)+1$. For $f\in H^0(K-D)$, the maps
\[
\begin{aligned}
 m_f:H^1(D)&\longrightarrow H^1(K), & e_x^D&\longmapsto f(x)\odot e_x^K,\\
 \Tr:H^1(K)&\longrightarrow\T, & e_x^K&\longmapsto 0
\end{aligned}
\]
are well defined and linear. We call them \emph{multiplication by $f$}
and \emph{trace}, respectively. The trace is an isomorphism, and the
\emph{residue pairing}
\[
 \Res\colon H^1(D)\times H^0(K-D)\longrightarrow\T,\qquad
              (\alpha,f)\longmapsto\Tr(m_f(\alpha))
\]
is perfect. More precisely, it induces an isomorphism of evaluation
modules
\[
   H^0(K-D)\xrightarrow{\ \sim\ } H^1(D)^\vee,\qquad
   f\longmapsto\bigl(e_x^D\mapsto f(x)\bigr),
\]
and an isomorphism of tropical modules
\[
  H^1(D)\xrightarrow{\ \sim\ } H^0(K-D)^\vee,\qquad
                    e_x^D\longmapsto\ev_x,
\]
where $\ev_x(f)=f(x)$. In particular, $h^1(D)=h^0(K-D)$.
\end{theorem}

Mikhalkin and Zharkov \cite[\S\S3.4 and 4.3]{MZ} consider the sheaves of
regular and rational functions on a tropical curve $C$ and use
$\check H^1(C,\mathcal O^\times)$ to classify line bundles on $C$,
where $\mathcal O^\times$ is the sheaf of invertible regular functions.
For a divisor $D$, they define the \emph{number} $h^1(D)$ by postulating
Serre duality \cite[just before Theorem~7.3]{MZ}. We construct the
\emph{module} $H^1(D)$ and prove duality.

At the end of Appendix~\ref{sec:localpp}, we discuss sheaf cohomology on
metric graphs and a potential difficulty in formulating a tropical analogue of
the long exact sequence in cohomology.

\Needspace{11\baselineskip}
\subsection{Riemann--Roch}\label{sec:rrintro}
One way to prove Riemann--Roch on a compact Riemann surface is to
compute the index of the Dolbeault operator using the Atiyah--Singer
index theorem \cite[\S4, (4.3)]{AS}. In \S\ref{sec:index}, we give
an analogous index formula for metric graphs. To a generic choice
of real heights $t$ at the vertices of a loopless model of $\G$ supporting
$D$, we associate a divisor $b(D,t)$ of degree $\deg D+1-g$.
As we vary $t$, the least degrees of its positive and negative
parts are $h^0(D)$ and $h^1(D)$, respectively. Since the difference
of the two degrees is constant, the minima occur together, giving
\[
                     h^0(D)-h^1(D)=\deg D+1-g.
\]

\looseness=-1
The divisor $b(D,t)$ arises from an interpolation problem: when
do prescribed heights $t$ extend to a finite section of $D$?
For arbitrary heights, there is one inequality to check at each
vertex $v$, namely $b_v(D,t)>0$, where $b_v(D,t)$ is the coefficient
of $(v)$ in $b(D,t)$. If $D$ has no finite section, at least one
inequality fails for every choice of heights. Can we choose the
heights so that \emph{all} the inequalities fail?

The answer is yes. Failure at $v$ persists under small perturbations
of the heights and also when we raise the height at any other vertex.
Thus the sets of heights for which the individual inequalities fail
form a \emph{monotone cover} in the sense of Lemma~\ref{lem:monotone}.
Suppose we require the heights to be nonnegative and insist on
failure only at vertices of positive height. The lemma allows us
to make the height at some vertex arbitrarily large subject to
these conditions. We will see that this property passes from a
vertex to its neighbors and hence, by connectedness, to all vertices.
Taking coordinatewise maxima then gives a single choice of heights
for which all the inequalities fail. We first encounter a monotone
cover in the proof of Lemma~\ref{lem:selection}, the key step in our
computation of $h^0(D)$.

Write $|D|$ for the set of effective divisors linearly equivalent
to $D$. Fix a loopless model of $\G$ with vertex set $V$.
We obtain a new proof of Luo's theorem that $V$ is
\emph{rank-determining}. In other words, for every divisor $D$
on $\G$, whether or not supported on $V$, there is an effective
divisor $E$ of degree $r(D)+1$ supported on $V$ with
$|D-E|=\varnothing$. In \S\ref{sec:related}, we explain how this
allows us to deduce the original Riemann--Roch theorem for finite
graphs \cite[Theorem~1.12]{BN} from the metric graph case.

In addition, given \emph{any} such $E$, we can find an effective divisor $F$
of degree $r(K-D)+1$ supported on the remaining vertices with
$|K-D-F|=\varnothing$. Moreover, on each subdivision supporting
$D$, there is a generic height $t$ for which $b(D,t)=E-F$
(Theorems~\ref{thm:vertices} and~\ref{thm:partners}).

\subsection*{Formalization in Lean}
The main results of this paper have been formalized in Lean~4
using Mathlib. These include the construction of $H^0(D)$ and
$H^1(D)$, the interpretation of rank in terms of evaluation
dimension, tropical Serre duality, and the index formula and its
applications. The formalization gives two proofs of
\eqref{eq:rr}. One uses the index formula and Serre duality as
in \S\ref{sec:index}. The other finds a generic height $t$ for
which $b(D,t)^+$ and $b(D,t)^-$ have degrees $r(D)+1$ and
$r(K-D)+1$, respectively, without appealing to duality.
The Lean formalization is available at
\url{https://github.com/mbaker386/tropical-riemann-roch-lean}.

\subsection*{Acknowledgments}
I thank Oliver Lorscheid, Sam Payne, and Ravi Vakil for helpful discussions,
and Sergey Norin\footnote{Sergey Norin went by the name Serguei Norine two decades ago when we wrote our first paper on the subject.} for the collaboration which kicked this all off.

\subsection*{The origins of this paper and the role of \texorpdfstring{A.I}{A.I.}}
This paper was written in collaboration with ChatGPT 6.3 Astra,
which helped with both the mathematics itself and the exposition
of the results. I also used Claude Opus 5.6 for proofreading.
I subsequently used OpenAI's Codex to write the Lean proofs,
with ChatGPT's help in planning and reviewing the formalization.

The project began nearly 20 years ago. Ever since Norine and I
proved the Riemann--Roch theorem for graphs, I have wanted to
find a more ``cohomological'' approach to the subject, in which
one could define $H^1(D)$ and its dimension intrinsically and deduce the equality
$h^1(D)=h^0(K-D)$ from a suitable analogue of Serre duality.

\looseness=-1
I tried many different things and computed lots of examples, and in
2014 I spent some time working on this problem with Ravi Vakil.
We were unable to find a satisfactory general framework, but our
discussions left me with a strong feeling, which I've held on to
for the last decade or so, that there really \emph{should be}
such a theory. I continued to discuss the problem with other
mathematicians over the years, including Oliver Lorscheid and
Sam Payne, but I never managed to crack this particular nut.

It was not until the advent of modern large language models that
I was finally able to put the pieces together in the right way.
ChatGPT's assistance was crucial in bringing this long-standing
dream to fruition. Among other things, it helped me find the
definitions of evaluation dimension and tropical principal parts.

Had someone told me in 2007 that I would still be thinking about
this problem nearly twenty years later, I doubt I would have been
particularly surprised. Had they told me who my collaborator
would be, I would have been astonished.

\section{Global sections and linear functionals}\label{sec:graphs}

\subsection{Divisors on metric graphs}
A metric graph $\G$ can be obtained from a finite connected graph
$G=(V,\mathcal E)$ by assigning a positive length $\ell_e$ to each
edge and endowing the resulting space with the path metric.
We call $G$, together with the edge lengths, a \emph{model} of $\G$.
Any two models of $\G$ admit a common refinement, obtained by
taking the union of their vertex sets and subdividing the edges
accordingly (see \cite[\S2]{BF}). Since subdivision increases the
number of vertices and edges by the same amount, the genus
$g=|\mathcal E|-|V|+1$ of $\G$ is independent of the model.

We can always subdivide to obtain a loopless model whose vertex set
contains any prescribed finite set of points of $\G$. By subdividing
further, we can make the model \emph{simple}, i.e., free of loops
and parallel edges.

The \emph{valence} $\val(x)$ is the number of tangent directions at $x$. A \emph{branch point}
is a point with valence at least three. A \emph{segment} is an embedded arc with its own arclength
coordinate. Its length can exceed the distance between its endpoints.

A \emph{divisor} $D$ on $\G$ is a finite formal sum $\sum_x a_x\,(x)$
with $a_x\in\Z$. We write $D(x)=a_x$, $\deg D=\sum_x a_x$, and
$\supp D=\{x:a_x\ne0\}$. We order divisors coefficientwise. If
$D\ge0$, we call $D$ \emph{effective} and think of $a_x$ as the number
of \emph{chips} at $x$. We say that an effective divisor $D$
\emph{contains} an effective divisor $E$ if $D\ge E$.
A model \emph{supports} $D$ if its vertex set contains
$\supp D$. Write $D=D^+-D^-$, where $D^\pm(x)=\max\{\pm D(x),0\}$.
The \emph{canonical divisor} is
\[
               K=\sum_x\bigl(\val(x)-2\bigr)\,(x).
\]
Only vertices contribute, and summing the valences gives
$\deg K=2|\mathcal E|-2|V|=2g-2$.

A \emph{rational function} is a continuous real-valued function on $\G$ which is affine with integral
slopes on the edges of some model. Piecewise linear functions on $\G$ are understood to
have finitely many pieces. With $\partial_\tau$ denoting the outgoing derivative in the direction
$\tau$, set
\[
                      (\dv f)(x)=-\sum_{\tau\text{ at }x}\partial_\tau f .
\]
Our sign convention corresponds to using the minimum for tropical
addition.
For example, at an interior point of an oriented edge, the
coefficient of $\dv f$ is the left slope minus the right slope.
Summing over a model on which $f$ is affine on each edge gives
$\deg\dv f=0$, since the two contributions from each edge cancel.
If $\dv f=0$, all outgoing slopes at a minimum of $f$ must vanish.
The minimum locus is then both open and closed, so $f$ is constant.

We say $D'$ and $D$ are \emph{linearly equivalent}, written $D'\sim D$,
if $D'=D+\dv h$ for a rational function $h$. Put
\[
 \begin{split}
 |D|&=\{D'\ge0:D'\sim D\},\\
 H^0(D)=R(D)&=\{f\text{ rational}:D+\dv f\ge0\}\cup\{\infty\}.
 \end{split}
\]
Here $|D|$ is the \emph{complete linear system} of $D$.
We say that a rational function $f$ is \emph{regular at $x$
relative to $D$} if $(D+\dv f)(x)\ge0$, and that it has a \emph{pole
of order $m$} there if $(D+\dv f)(x)=-m<0$. A pole of order one is called
\emph{simple}. Thus, a rational function is a global section of $D$
if and only if it is regular at every point relative to $D$.
On an open edge disjoint from $\supp D$, regularity at every point
is equivalent to concavity.

The pointwise minimum of two sections is again a section,
and sections are also closed under adding a real constant. This makes $R(D)$ a
\emph{tropical module}. If $D'=D+\dv h$, the map $f\mapsto f-h$ identifies
$R(D)$ with $R(D')$ as evaluation modules. Thus $h^0(D)$ depends
only on the linear equivalence class of $D$.

We call an effective divisor $E$ with $|D-E|=\varnothing$ a \emph{test divisor}
for $D$. In the terminology of \cite{BN}, the rank $r(D)$ is given by
\begin{equation}\label{eq:test}
        r(D)+1=\min\{\deg E:E\ge0,\ |D-E|=\varnothing\}.
\end{equation}
Any effective divisor of degree greater than $\deg D$ is a test divisor, and
the zero divisor is a test divisor if and only if $|D|$ is empty. In the latter
case, $r(D)=-1$.

\begin{example}[Why the evaluations matter]\label{ex:lollipop}
Consider the two graphs of Figure~\ref{fig:tail}.
Take $I=[0,1]$, $p=0$, $q=1$, and $D=(p)$. A finite $f\in R_I(D)$
is concave, with initial slope at most one and final slope at least
zero. Since the slopes are integers, the functions with $f(p)=0$
are precisely
\[
                     f_c(t)=\min(t,c)\qquad(0\le c\le1).
\]
We have $D+\dv f_c=(c)$, including when $c$ is an endpoint.
Thus every point of $I$ occurs in the linear system and $r_I(D)=1$.

Let $u=f_s$ for some $0<s<1$. Take any two points $a,b$ with
$a<s<b$. Write a finite section as $f(t)=\min(t+A,B)$. The
inequalities $f(a)\ge a$ and $f(b)\ge s$ give $A\ge0$ and $B\ge s$,
so $f\ge u$. In fact, we have the interpolation formula
\begin{equation}\label{eq:interval}
              f(s)=\min\{s-a+f(a),f(b)\}.
\end{equation}

Could a single point $a$ suffice in Definition~\ref{def:edim}?
Up to translation, every candidate for $u$ is $f_s$ with $0\le s\le1$.
If $a<s$, the section $f_a$
agrees with $f_s$ at $a$ but is smaller at $s$. If $a>s$, use
$f_a+s-a$ instead. Thus the only possible point is $s$ itself,
and we can exclude it. This proves that $\ED R_I(D)=2$.

Now let $\G=I\cup_q C$. Every finite $f\in R_\G(D)$ is constant
on $C$. Indeed, otherwise cutting $C$ at $q$ gives a nonconstant
concave function with equal endpoint values. By integrality, the
two outgoing slopes along $C$ at $q$ are then both at least one.
The slope toward $p$ is at least $-1$, since the slope from $p$
to $q$ never exceeds one. This contradicts regularity at $q$.
Restriction and constant extension therefore identify $R_\G(D)$
with $R_I(D)$. The divisors in the linear system on $\G$ are still
precisely the $(c)$ with $c\in I$. No point of $C\setminus\{q\}$ is
covered, so $r_\G(D)=0$.

Now take $u=f_1$, extended constantly to
$C$. Since $f(t)-t$ is nonincreasing on $I$, the inequality
$f(x)\ge u(x)$ at \emph{any} $x\in C$ implies $f\ge u$ on $\G$.
Thus $\ED R_\G(D)=1$.
\end{example}

\subsection{Compactness}
We view an effective divisor $E$ as a measure giving mass $E(x)$ to $x$.

\begin{lemma}\label{lem:compact}
Every finite section of $D$ has slopes bounded in absolute value by
$\deg D^+$. For any $q\in\G$, the finite sections with $f(q)=0$
form a compact set in the uniform norm. If finite sections $f_j$
converge uniformly to $f$, then $f$ is a finite section and the
measures $D+\dv f_j$ converge weakly to $D+\dv f$.
\end{lemma}
\begin{proof}
Fix a loopless model supporting $D$ and orient its edges.
Each affine piece of a finite section $f$, say from $x$ to $y$
with slope $m$, contributes $m\bigl((y)-(x)\bigr)$ to $\dv f$.
If $m\ne0$, choose $a$ strictly between $f(x)$ and $f(y)$.
In the sum of $\dv f$ over $\{f<a\}$, this piece contributes
$-|m|$ and no piece contributes positively. Since $D+\dv f\ge0$,
it follows that $|m|\le\deg D^+$.

Let $f_j$ be finite sections with $f_j(q)$ bounded. By the slope
bound, their vertex values are bounded as well. By concavity, the
slopes on the maximal affine pieces of each edge are strictly decreasing integers,
so only finitely many lists are possible. Passing to a subsequence,
we may fix these lists and assume that the vertex values and the
lengths of the pieces converge. Then $f_j$ converges uniformly
to a rational function $f$.

By the formula above, $D+\dv f_j$ converges weakly to $D+\dv f$
term by term, since a piece shrinking to a point contributes zero
in the limit. Thus $D+\dv f\ge0$, proving compactness when
$f_j(q)=0$. If the original sequence converges uniformly to $f$,
every subsequence has a further subsequence with this same weak
limit, as desired.
\end{proof}

\subsection{The dual of the module of global sections}
Let $u$ and $f$ be finite sections of $D$. How far can we raise the
lower bound $u$ and still have $f$ above it? The answer is
\[
          \max\{c\in\R:f\ge u+c\}=\min_{x\in\G}\{f(x)-u(x)\}.
\]
As $f$ varies, this expression defines a tropical linear functional.
As we will see shortly, \emph{every} nonzero linear functional on $R(D)$ arises
in this way.

Recall that $a\oplus b=\min(a,b)$ and $a\x b=a+b$ in $\T$,
with $\infty$ absorbing for multiplication.
A \emph{tropical module}, or $\T$-module, is a commutative monoid
$(M,\oplus,\zero)$ with an action of the multiplicative monoid $(\T,\x,0)$.
We require
\[
 a\x(m\oplus n)=(a\x m)\oplus(a\x n),\qquad
 (a\oplus b)\x m=(a\x m)\oplus(b\x m)
\]
and $\infty\x m=a\x\zero=\zero$ for all $a,b\in\T$ and $m,n\in M$.
Such a module is also called a \emph{semimodule} over $\T$.
Since $0\oplus 0=0$, we have $m\oplus m=m$.

The rule $m\le n$ if $m\oplus n=m$ defines a partial order on $M$,
agreeing with the usual order when $M=\T$. Thus $\zero$ is the
greatest element of $M$. A linear map preserves zero, sums, and scalar
multiples, and in particular preserves the partial order. The
operations on $M^\vee$ are defined pointwise.\footnote{All duals in this
paper are algebraic, i.e., we impose no continuity requirement.}
Spans always consist of finite linear combinations.
Write $\ev_x(f)=f(x)$ for evaluation at $x$.

\Needspace{9\baselineskip}
\begin{lemma}[Normal form]\label{lem:normal}
If $|D|\ne\varnothing$, each nonzero linear functional on $R(D)$ has the form
\begin{equation}\label{eq:normal}
 \lambda_u(f)=\min_{x\in\G}\big(f(x)-u(x)\big)
\end{equation}
for a unique finite $u\in R(D)$. Conversely, every such $u$ defines a nonzero
linear functional. We have $\lambda_u(u)=0$, and $u$ is the least
section $f$ with $\lambda_u(f)\ge0$. More precisely, for any finite $f\in R(D)$ and $c\in\R$,
\begin{equation}\label{eq:translate}
              \lambda_u(f)\ge c\quad\Longleftrightarrow\quad f\ge u+c .
\end{equation}
Moreover, $R(D)^\vee$ is generated by the evaluations $\ev_x$.
\end{lemma}
\begin{proof}
For any finite $u\in R(D)$, formula \eqref{eq:normal} defines a linear
functional satisfying \eqref{eq:translate} and $\lambda_u(u)=0$.
In particular, $u$ is the least section on which $\lambda_u$ is
nonnegative, proving uniqueness.

Conversely, let $\lambda$ be nonzero. For finite sections $f,g$,
put $\epsilon=\|f-g\|_\infty$. Since $f\le g+\epsilon$, we have
$\lambda(f)\le\lambda(g)+\epsilon$. Taking $g$ with
$\lambda(g)<\infty$ shows that $\lambda$ is finite on every
finite section. Interchanging $f$ and $g$ now gives
\[
            |\lambda(f)-\lambda(g)|\le \|f-g\|_\infty .
\]
Thus $Z=\{f\in R(D):\lambda(f)=0\}$ is compact. Indeed, $Z$ is the image
of the compact family of finite sections normalized at a fixed point
(Lemma~\ref{lem:compact}) under the continuous map $f\mapsto f-\lambda(f)$.
The closed subsets $\{g\in Z:g\le f\}$ of $Z$, as $f$ ranges
over $Z$, have the finite intersection property since $Z$ is
closed under pointwise minimum. By compactness, they have a common
element $u$, which is therefore the least element of $Z$.

Now if $\lambda(f)\ge0$ and $f$ is finite, then $f\ge f-\lambda(f)\ge u$.
Conversely, $f\ge u$ implies $\lambda(f)\ge\lambda(u)=0$. Applying
this equivalence to $f-c$ gives \eqref{eq:translate} for $\lambda$,
so $\lambda(f)=\min_\G(f-u)$.

Finally, take a model with vertex set $V$ containing $\supp D$ and all
breaks of $u$. For every finite $f\in R(D)$, the difference $f-u$ is
concave on each edge, so its minimum occurs at an endpoint. Thus
\[
             \lambda_u=\bigoplus_{v\in V}(-u(v))\odot\ev_v .
\]
\end{proof}

Here is the connection with Definition~\ref{def:edim}.
Let $M$ be any submodule of $R(D)$, let $u\in M$ be finite,
and let $S\subset\G$ be a nonempty finite set. The inequalities
$f(s)\ge u(s)$ for $s\in S$ imply $f\ge u$ for every $f\in M$
if and only if
\begin{equation}\label{eq:minimum}
       \min_\G(f-u)=\min_{s\in S}\{f(s)-u(s)\}
                         \qquad(f\in M,\ f\ne\infty).
\end{equation}
Indeed, apply the implication to $f-c$, where $c$ is the minimum
on the right. The converse follows by comparing both sides with
zero. Thus we are asking how few points suffice to compute
$\lambda_u$ on $M$ for some fixed $u$, if we must be able to
avoid any finite set.

\subsection{Extending values at the vertices}\label{sec:ext}
We will use the following interpolation criterion both for Serre
duality (Lemma~\ref{lem:scalar}) and for the index formula
(Theorem~\ref{thm:index}). The question it answers is: 
when do prescribed vertex values extend to a section of $D$?

Fix a loopless model $G=(V,\mathcal E)$ supporting $D$. By a
\emph{height function}, or simply a \emph{height}, we mean a
function $t\colon V\to\R$. Write $t_v=t(v)$. For each end $v$
of an edge $e=vw$, let
\[
      s^v_e(t)=\frac{t_w-t_v}{\ell_e},\qquad
      k^v_e(t)=\ceil{s^v_e(t)}.
\]
Thus $s^v_e(t)$ is the outgoing slope at $v$ of the linear
interpolant on $e$ and $k^v_e(t)$ is its ceiling.

\begin{lemma}\label{lem:extension}
A height $t$ extends to a finite section of $D$ if and only if
\[
                 \sum_{e\ni v} k^v_e(t)\le D(v)
                              \qquad(v\in V).
\]
\end{lemma}
\begin{proof}
On an edge $e=vw$, a finite section extending $t$ is concave, so its outgoing slope at $v$
is at least $s^v_e(t)$, hence at least $k^v_e(t)$ by integrality.
We can attain these bounds at both ends simultaneously. Indeed, write
$s^v_e(t)=n+\theta$ with $n\in\Z$ and $0\le\theta<1$. Starting at $v$,
use slope $n+1$ along a segment of length $\theta\ell_e$ and slope $n$ for the rest
of the edge. The outgoing slope at $w$ is then $-n=\ceil{-s^v_e(t)}$.
For $\theta=0$, this construction just gives linear interpolation.

Doing this on every edge gives a rational function $f_t$ for which
\[
                (D+\dv f_t)(v)=D(v)-\sum_{e\ni v} k_e^v(t).
\]
These are the largest possible coefficients at the vertices among all
rational extensions which are concave on each edge. The coefficients in the open edges
are nonnegative, proving the lemma.
\end{proof}

\section{Computing the evaluation dimension}\label{sec:computing}

The goal of this section is to prove the following result.

\begin{theorem}\label{thm:dim}
For every divisor $D$ on $\G$ we have $h^0(D)=r(D)+1$.
\end{theorem}

We may assume $|D|\ne\varnothing$, since otherwise both sides vanish.
Note that in Definition~\ref{def:edim}, the points have to be distinct, whereas
a test divisor for $D$ can have multiplicities. We first address this minor issue.

\begin{lemma}\label{lem:simple}
There is a test divisor of degree $r(D)+1$ consisting of distinct points.
\end{lemma}
\begin{proof}
Put $k=r(D)+1$. The set $Z$ of tuples $(p_1,\ldots,p_k)$ for which
some $E\in|D|$ contains $(p_1)+\cdots+(p_k)$ is closed in $\G^k$.
(Indeed, for a convergent sequence of such tuples, choose
corresponding sections normalized at a fixed point and pass to a
uniformly convergent subsequence by Lemma~\ref{lem:compact}.
The differences $E-\sum_i(p_i)$ have a nonnegative weak limit,
so the limiting section works.) The complement of $Z$ is nonempty by the
definition of rank. Since $\G$ has no isolated points, the tuples
with distinct entries are dense.
\end{proof}

\subsection{From inequalities to a test divisor}\label{sec:fromineq}
Suppose that $k$ inequalities suffice in Definition~\ref{def:edim},
and let $u$ be the corresponding section. Put $E=D+\dv u$.
Taking $A=\supp E$ in Definition~\ref{def:edim}, we can choose
$p_1,\ldots,p_k$ \emph{away from the chips of $E$}.

Let $f\in R(D)$ be finite. By \eqref{eq:minimum}, the function
$f-u$ attains its minimum at some $p_i$. Since $E(p_i)=0$
and all outgoing slopes of $f-u$ at $p_i$ are nonnegative, we have
\[
           0\le (D+\dv f)(p_i)
             =(\dv(f-u))(p_i)\le 0.
\]
Thus every divisor in $|D|$ misses at least one of the $p_i$.
It follows that $(p_1)+\cdots+(p_k)$ is a test divisor for $D$,
so $r(D)+1\le k$. Taking the minimum over all such $k$ gives
$r(D)+1\le h^0(D)$.

\subsection{From a test divisor to inequalities}\label{sec:selection}
We begin with an elementary lemma which we will use several times.
In each application, we are given a finite set $I$ and a finite open cover
$(U_i)_{i\in I}$ of $\R^I$, and we would like to find a point
$t=(t_i)_{i\in I}$ belonging to every $U_i$.
The idea is to ask for a little less at first. We start at the
origin and try to increase one coordinate at a time, requiring
only that $t\in U_i$ whenever $t_i>0$.
Under a natural monotonicity hypothesis, we can get arbitrarily
far from the origin while satisfying this weaker condition.

\begin{lemma}[Monotone covers]\label{lem:monotone}
Let $I$ be a nonempty finite set and let $(U_i)_{i\in I}$ be an
open cover of $\R^I$. Suppose that increasing any coordinate other
than the $i$th preserves membership in $U_i$. Then the set
\[
 \mathcal A=\{t\in\R_{\ge0}^I : t\in U_i\text{ whenever }t_i>0\}
\]
is unbounded and closed under coordinatewise maxima.
\end{lemma}
\begin{proof}
The assertion about maxima follows at once. Indeed, if
$\max(s_i,t_i)=s_i>0$ for $s,t\in\mathcal A$, then $s\in U_i$, and passing
from $s$ to $\max(s,t)$ leaves the $i$th coordinate unchanged.

Suppose $\mathcal A$ is bounded. Since $0\in\mathcal A$, we can choose $x$ in the
compact set $\overline{\mathcal A}$ maximizing $\sum_i x_i$. Choose $i$ with
$x\in U_i$. By openness, for some $\epsilon>0$ we have
$t+\epsilon e_i\in U_i$ for all $t$ sufficiently close to $x$,
where $e_i$ is the $i$th coordinate vector. If $t\in\mathcal A$, then
$t+\epsilon e_i$ still belongs to every $U_j$ with $j\ne i$ and
$t_j>0$. Thus $t+\epsilon e_i\in\mathcal A$ for all $t\in\mathcal A$ sufficiently
close to $x$. Letting $t$ tend to $x$ gives
$x+\epsilon e_i\in\overline{\mathcal A}$, a contradiction.
\end{proof}

\medskip
Suppose now that $E$ is a nonzero test divisor for $D$. Given a finite
section $f$ of $D$, there must be some point $p$ at which
$D+\dv f$ has fewer chips than $E$. Can we find such a point
knowing only the values of $f$ on $\supp E$?

The answer is yes. In fact, we can arrange that \emph{every} point
at which a certain minimum is attained has this property.
For the application to Theorem~\ref{thm:dim}, we need only the case in which the chips of
$E$ are at distinct points.

\begin{lemma}[Selection lemma]\label{lem:selection}
Let $E=\sum_{i=1}^k m_i(p_i)$ be a nonzero test divisor for $D$,
where the $p_i$ are distinct and the $m_i$ are positive integers.
There exist $t_1,\ldots,t_k\in\R$ such that for every finite
section $f$ of $D$,
\[
       f(p_i)-t_i=\min_j\{f(p_j)-t_j\}
              \quad\Longrightarrow\quad (D+\dv f)(p_i)<m_i.
\]
\end{lemma}
\begin{proof}
Let $U_i$ be the set of $t\in\R^k$ for which the implication in
the lemma holds at $i$ for every finite section $f$. Increasing
$t_j$ for $j\ne i$ can only make it harder for $i$ to attain the
minimum. Also, $U_i$ is open. Indeed, given a convergent sequence
in its complement, normalize the witnessing sections at a fixed
point and pass to a uniformly convergent subsequence as in
Lemma~\ref{lem:simple}. Both the condition $D+\dv f\ge m_i(p_i)$
and the inequalities defining a minimum persist in the limit.

We claim that the $U_i$ cover $\R^k$. Otherwise, for some $t$
and each $i$ we can find a finite section $f_i$ for which $i$ attains
the minimum and $(D+\dv f_i)(p_i)\ge m_i$. Translating $f_i$
so that $f_i(p_i)=t_i$, we have $f_i(p_j)\ge t_j$ for all $j$.
Thus $f=\min_i f_i$ agrees with $f_j$ at $p_j$, so each outgoing
slope of $f$ at $p_j$ is at most the corresponding slope of $f_j$.
It follows that $D+\dv f$ contains $E$, a contradiction.

By Lemma~\ref{lem:compact}, there is an $L>0$ such that
$|f(x)-f(y)|<L$ for all finite sections $f$ and all $x,y\in\G$.
By Lemma~\ref{lem:monotone}, we can choose $t\in\mathcal A$ with $t_j>L$ for some
$j$. If $t_i>0$, then $t\in U_i$ by definition of $\mathcal A$. If $t_i=0$,
then $f(p_j)-t_j<f(p_i)-t_i$ for every finite $f$, so again
$t\in U_i$. Thus $t$ has the desired property.
\end{proof}

\begin{proof}[Conclusion of the proof of Theorem~\ref{thm:dim}]
Put $k=r(D)+1$. Choose a test divisor $E=(p_1)+\cdots+(p_k)$
with the $p_i$ distinct using Lemma~\ref{lem:simple}, and choose
$t_1,\ldots,t_k$ using Lemma~\ref{lem:selection}.
Let $\lambda$ be the nonzero linear functional
\[
                  \lambda(f)=\min_i\{f(p_i)-t_i\}.
\]
Write $\lambda=\lambda_u$ by Lemma~\ref{lem:normal}.
Since $\lambda(u)=0$, we have $u(p_i)\ge t_i$ for every $i$.
We claim that equality holds for every $i$.

\begin{samepage}
Indeed, if $u(p_i)>t_i$ for some $i$, then for every finite section $f$,
\[
             \lambda(f)\le f(p_i)-u(p_i)<f(p_i)-t_i.
\]
Thus $i$ never attains the minimum defining $\lambda(f)$.
By Lemma~\ref{lem:selection}, every $D+\dv f$ would then miss
some $p_j$ with $j\ne i$, so $E-(p_i)$ would be a test divisor,
contrary to the minimality of $\deg E$.
\par
\end{samepage}

It follows that for every finite section $f$, the minimum of $f-u$
is attained at some $p_i$. Moreover, applying Lemma~\ref{lem:selection}
to $u$ shows that $D'=D+\dv u$ has no chip at any $p_i$.

If $f-u$ attains its minimum at $p_i$, it does so throughout
the connected component of $\G\setminus\supp D'$ containing $p_i$.
Indeed, the minimum locus is closed in this component and is also
open, since at a minimum all outgoing slopes are nonnegative and
their sum is at most zero by $D'+\dv(f-u)\ge0$. Thus we may move
each $p_i$ anywhere in its component without affecting
\eqref{eq:minimum}. In particular, we can keep the points distinct
and avoid any prescribed finite set, proving that $h^0(D)\le k$.
\end{proof}

Notice that for any submodule $M\subseteq R(D)$ and any fixed
finite $u\in M$, it suffices in Definition~\ref{def:edim} to
consider the single exceptional set $A=\supp(D+\dv u)$. Indeed,
the same argument allows us to move the points once we have
chosen them outside $A$.

\subsection{Tropical linear series}\label{sec:series}
How much of Theorem~\ref{thm:dim} carries over to a nonzero submodule
$M$ of $R(D)$? We use the two ranks of
\cite[Definitions~1.1 and~1.2]{CD}, adjoining the zero section $\infty$
to the modules considered there and in \cite{JP}. The \emph{Baker--Norine
rank} $r_{\rm BN}(D,M)$, abbreviated $r_{\rm BN}(M)$ when $D$ is
understood, is the largest $r$ such that every effective divisor
of degree $r$ is contained in $D+\dv f$ for some finite $f\in M$.
The \emph{independence rank} $r_{\rm ind}(M)$ is the supremum of
the sizes of tropically independent families of finite sections in $M$. Finite
sections $f_1,\ldots,f_k$ are \emph{tropically independent} if
for every choice of real constants $a_i$, there is some $x\in\G$ at which
$\min_i\{f_i(x)+a_i\}$ is attained at just one index.

\begin{prop}\label{prop:series}\postdisplaypenalty=10000
We have
\begin{equation}\label{eq:series}
     r_{\rm BN}(M)+1\ \le\ \ED M\ \le\ r_{\rm ind}(M).
\end{equation}
Equality holds on the left if the finite sections of $M$ form a
closed set in the uniform norm, in particular if $M$ is finitely generated.
\end{prop}
\begin{proof}
Suppose $k$ inequalities suffice for $M$ in Definition~\ref{def:edim}.
As in \S\ref{sec:fromineq}, choose the $p_i$ away from the chips of
$D+\dv u$. Then no $D+\dv f$ with $f\in M$ finite contains
$\sum_i(p_i)$, proving the first inequality.

If the finite sections of $M$ form a closed set, those with $f(q)=0$
at a fixed $q\in\G$ form a compact set by Lemma~\ref{lem:compact}.
Thus the proof of Theorem~\ref{thm:dim} applies to $M$, taking as
test divisors the effective divisors contained in no $D+\dv f$
with $f\in M$ finite. Indeed, compactness allows
us to pass to limits in Lemmas~\ref{lem:simple} and~\ref{lem:selection}
and to construct the least section in Lemma~\ref{lem:normal}.

For finite generators $g_1,\ldots,g_n$ normalized at $q$, compactness
is immediate. The normalized sections are the continuous image of the compact set
$\{a\in[0,\infty]^n:\min_i a_i=0\}$ under $a\mapsto\min_i(g_i+a_i)$.
Taking the inverse image under $f\mapsto f-f(q)$ gives the
closed set of all finite sections of $M$.

For the second inequality, we may assume that $r_{\rm ind}(M)<\infty$.
Consider a family of finite sections $f_1,\ldots,f_k$
of $M$ such that in $u=\min_i f_i$, each $f_i$ attains the minimum
uniquely somewhere. Such a family must be tropically independent.
Indeed, if $a_i=\min_j a_j$, then $f_i+a_i$ is still uniquely minimal
wherever $f_i$ alone gave the minimum. Thus $k\le r_{\rm ind}(M)$.

Choose such a family with $k$ as large as possible. For each $i$, choose a point $p_i$ where
$f_i$ alone gives the minimum. These points are distinct and can be chosen to
avoid any given finite set, since the strict inequalities persist on a
neighborhood. If $f\in M$ satisfies
$f(p_i)\ge u(p_i)$ for all $i$ but $f(x)<u(x)$ somewhere, adjoin
$f+\epsilon$ to our family with $0<\epsilon<u(x)-f(x)$. The new section alone
gives the minimum at $x$, and each $f_i$ still does so at $p_i$,
contrary to maximality. Thus $\ED M\le k$.
\end{proof}

For a tropical linear series of rank $r$ in the sense of Jensen and
Payne \cite[Definition~1.4]{JP}, the first two axioms give
$r_{\rm BN}(M)\ge r$ and $r_{\rm ind}(M)\le r+1$, so $\ED M=r+1$.

Suppose now that $M$ is finitely generated. As noted in
\cite[following Definition~1.4]{CD}, the two ranks are independent
of the choice of $D$ with $M\subseteq R(D)$. Proposition~\ref{prop:series}
gives a criterion involving only the tropical module and its evaluations.
Indeed, the condition $r_{\rm ind}(M)=r_{\rm BN}(M)+1$ defining a
tropical linear series in \cite[Definition~1.4]{CD} is equivalent to
\[
                        \ED M=r_{\rm ind}(M).
\]

The right-hand side is an invariant of the abstract module
\cite[\S1, p.~3]{AGG}. Indeed, $f_1,\ldots,f_k$ are tropically dependent
if and only if, for some $a_i\in\R$, deleting any one summand
leaves $\bigoplus_i a_i\x f_i$ unchanged. Example~\ref{ex:lollipop}
shows that the abstract module does not determine
the Baker--Norine rank. For closed $M$, Proposition~\ref{prop:series}
tells us that remembering the evaluations suffices.

Closedness really does matter here. Recall our example with $I=[0,1]$, $p=0$, and $D=(p)$
from Example~\ref{ex:lollipop}. Delete the finite constant sections from $R_I(D)$.
The remaining finite sections are precisely those with initial slope one,
so together with $\infty$ they form a submodule $M$. Up to translation,
they are the $f_c$ with $0<c\le1$, and $f_c\to0$ as $c\downarrow0$.
The divisors $D+\dv f_c=(c)$ all miss $p$, whereas the divisors
$2D+\dv f_c=(p)+(c)$ cover every point but never contain $2(p)$.
Thus $r_{\rm BN}(D,M)=0$ and $r_{\rm BN}(2D,M)=1$. Applying
\eqref{eq:series} to $2D$ gives $\ED M\ge2$, and the two inequalities
in Example~\ref{ex:lollipop} still suffice. Hence $\ED M=2$.

\section{Point classes and Serre duality}\label{sec:duality}

\subsection{Simple principal parts}
Let $L$ be a line bundle on a compact Riemann surface $X$. Under
Serre duality, the classes of \emph{simple} principal parts in
$H^1(X,L)$ act by evaluation on $H^0(X,\Omega_X^1\otimes L^{-1})$.

Indeed, if $z$ is a local coordinate vanishing at $x$ and $\sigma$
is a local basis for $L$, then $\sigma/z$ pairs with
$g(z)\,dz\otimes\sigma^{-1}$ by the formula $\Res_x(g(z)\,dz/z)=g(0)$
\cite[Chap.~II, \S\S7--8]{SerrePP}.
Since a section vanishing at every point is zero, these evaluations
span the dual. Thus the classes of simple principal parts span
$H^1(X,L)$.

This suggests taking a single generator $e_x$ for each $x\in\G$.
But what relations should we impose on these generators?

\subsection{Quotients of tropical modules}\label{sec:quotients}
A \emph{congruence} on a tropical module $M$ is an equivalence relation
compatible with addition and scalar multiplication (see
\cite[\S2.4]{GGPP}). To impose relations on $M$, we divide by the
smallest congruence containing the specified pairs, i.e., the
intersection of all such congruences. A linear map out of $M$ factors
uniquely through this quotient if and only if it respects the relations.

\Needspace{8\baselineskip}
We call $M$ \emph{separated} if linear functionals distinguish its
elements, or equivalently, if the canonical map
\[
     \iota_M\colon M\longrightarrow M^{\vee\vee},\qquad
     \iota_M(m)(\lambda)=\lambda(m)
\]
is injective.\footnote{We follow the terminology of Frenk
\cite[p.~50]{Fr}. Yoshitomi calls this property \emph{pre-reflexivity}
(see \cite[Proposition~3.8]{Y}).}
The image of $\iota_M$ is called the \emph{separated quotient} of $M$.
It is separated, since evaluation at the elements of $M^\vee$
distinguishes its points.

Every linear map $f\colon M\to N$ with $N$ separated factors uniquely
through the separated quotient of $M$. Indeed, if $f(m)\ne f(m')$,
some $\lambda\in N^\vee$ distinguishes them, so $\lambda\circ f$
distinguishes $m$ and $m'$. Uniqueness follows from surjectivity
onto the image. Taking $N=\T$, we see in particular that pullback
identifies the dual of the separated quotient of $M$ with $M^\vee$.

\subsection{A relation on a star}
Fix a divisor $D$ on $\G$. An \emph{admissible star} $S$ at
$v\in\G$ consists of one closed segment
in each outgoing direction at $v$. The segments, called the \emph{arms}
of $S$, meet only at $v$, and their interiors contain no branch points
or points of $\supp D$. Write $w_i$ for the other endpoint of the $i$th
arm and $\ell_i$ for its length.

Let $f$ be a function on $S$ which is affine of integral slope $n_i$
on the $i$th arm, measured away from $v$. Normalizing so that $f(v)=0$,
we have
\[
             f(w_i)=\ell_i n_i,\qquad
             (D+\dv f)(v)=D(v)-\sum_i n_i.
\]
\begin{samepage}
Thus $f$ has a simple pole at $v$ relative to $D$ precisely when
$\sum_i n_i=D(v)+1$.
We assign the same principal part $e_v$ to all such normalized
simple poles. 
\end{samepage}

\begin{definition}\label{def:star}
Let $F=\bigoplus_{x\in\G}\T e_x$ be the free tropical module
on the points of $\G$. Its elements are finite formal sums
$\bigoplus_x a_x\x e_x$ with $a_x\in\T$.
Let $Q(D)$ be the quotient of $F$ by the relations
\begin{equation*}\tag{*}\label{eq:star}
             e_v\oplus L_n=L_n,\qquad
             L_n=\bigoplus_i(\ell_i n_i)\x e_{w_i}
\end{equation*}
for every $v\in\G$, every admissible star at $v$, and every tuple of integers $n_i$
with $\sum_i n_i=D(v)+1$. Define $H^1(D)$ to be the separated quotient
of $Q(D)$, and write $e_x^D$ for the image of $e_x$ in $H^1(D)$.
\end{definition}

Thus, adding $e_v$ to the sum of the endpoint terms $f(w_i)\x e_{w_i}$
leaves that sum unchanged. Lemma~\ref{lem:scalar} will explain this
choice. Since \eqref{eq:star} says that $e_v\ge L_n$, it holds also for
$\sum_i n_i\le D(v)+1$. Indeed, decreasing any $n_i$ can only
decrease $L_n$.

\begin{example}[What separation does]\label{ex:separation}
For every $D$, each $e_x$ has nonzero image in $Q(D)$.
Indeed, the partition of $F$ into $\{\zero\}$ and its complement
defines a congruence, since a sum is $\zero$ only when both summands
are $\zero$, and finite scalar multiples of nonzero elements are
nonzero. Both sides of every relation \eqref{eq:star} belong to the
second class. The congruence generated by the relations is finer,
so it leaves $\zero$ in a class by itself.

What happens on passing to the separated quotient? Take
$\G=[0,1]$ and let $D$ be the zero divisor. Applying \eqref{eq:star}
at each endpoint with the entire interval as a single arm of slope one gives
\[
                e_0\ge 1\x e_1,\qquad e_1\ge 1\x e_0
                       \qquad\text{in }Q(0).
\]
Every $\lambda\in Q(0)^\vee$ therefore satisfies
$\lambda(e_0)\ge 2+\lambda(e_0)$, so $\lambda(e_0)=\lambda(e_1)=\infty$.
For $0<s<1$, the slopes $(0,0)$ give $e_s\ge e_0\oplus e_1$, so
$\lambda(e_s)=\infty$ as well. Thus every point class becomes
$\zero$ on passing to the separated quotient, so $H^1(0)=\{\zero\}$.
\end{example}

\Needspace{14\baselineskip}
\subsection{The dual of \texorpdfstring{$H^1(D)$}{H1(D)}}
The definition of $H^1(D)$ makes no reference to the canonical
divisor. Nor have we imposed any continuity condition on the
values of a linear functional on the point classes. The star relations alone
will force these values to form a section of $K-D$.

\begin{lemma}\label{lem:scalar}
For $\lambda\in H^1(D)^\vee$, define $u_\lambda\colon\G\to\T$ by
\[
                  u_\lambda(x)=\lambda(e_x^D).
\]
Then $\lambda\mapsto u_\lambda$ induces a canonical isomorphism
$H^1(D)^\vee\simeq R(K-D)$.
\end{lemma}
\begin{proof}
The map $\lambda\mapsto u_\lambda$ is linear, and it is injective
since the point classes generate $H^1(D)$. To determine its image,
recall that passing to the separated quotient does not change the
dual. Thus, by \eqref{eq:star} and the observation following Definition~\ref{def:star},
a function $u\colon\G\to\T$ belongs to the image if and only if
\begin{equation}\label{eq:scalarstar}
                 u(v)\ge\min_i\{u(w_i)+\ell_i n_i\}
\end{equation}
for every admissible star and every tuple of integers $n_i$ with
$\sum_i n_i\le D(v)+1$.
The edges incident to a vertex of a simple model supporting $D$
form an admissible star, and conversely, every admissible star occurs
in this way. (Keep its arms as edges and subdivide the rest of $\G$ as necessary.)

Clearly $u_{\zero}\equiv\infty$. We claim that if $\lambda\ne\zero$,
then $u=u_\lambda$ is finite everywhere. By injectivity, $u$ is
finite somewhere. Suppose $u(v)$ is finite and fix an arm $j$ at
$v$. Choose the $n_i$ for $i\ne j$ so large that
$u(w_i)+\ell_i n_i>u(v)$, and choose $n_j$ so that
$\sum_i n_i=D(v)+1$. Then \eqref{eq:scalarstar} forces
$u(w_j)+\ell_j n_j\le u(v)$, so $u(w_j)$ is finite.
Thus finiteness propagates along edges. (To get from any point
to any other, include both as vertices of a simple model supporting
$D$ and follow a path between them.)

Now let $u\colon\G\to\R$ be any function. Fix an admissible star
and put $s_i=(u(w_i)-u(v))/\ell_i$. How small can $\sum_i n_i$
be if \eqref{eq:scalarstar} fails? Failure means that $n_i>-s_i$
for every $i$, and the least integer strictly greater than $-s_i$
is $1-\ceil{s_i}$. Thus \eqref{eq:scalarstar} holds for all the
allowed tuples if and only if
\begin{equation}\label{eq:scalarcut}
 \sum_i(1-\ceil{s_i})\ge D(v)+2,
 \qquad\text{or equivalently}\qquad
 \sum_i\ceil{s_i}\le K(v)-D(v).
\end{equation}
This explains the $-2$ in $K(v)=\val(v)-2$! One unit comes from
allowing a simple pole at $v$ and the other from requiring the
least sum violating \eqref{eq:scalarstar} to be strictly greater
than $D(v)+1$.

Now fix a simple model supporting $D$, which therefore also
supports $K-D$. The inequalities on the right of \eqref{eq:scalarcut},
one for each vertex, are precisely the criterion of
Lemma~\ref{lem:extension} for the vertex values of $u$ to extend
to a section of $K-D$. Since every admissible star occurs in some
such model and any finite set can be included in the vertex set
of such a model, we conclude that \eqref{eq:scalarstar} holds on
all admissible stars if and only if \emph{on each finite subset
of $\G$, $u$ agrees with some section of $K-D$}.

To see that a single section then works everywhere, fix $q\in\G$.
The sections $f$ of $K-D$ with $f(q)=u(q)$ form a compact set
by Lemma~\ref{lem:compact}. In this set, the closed
conditions $f(x)=u(x)$ for $x\in\G$ have the finite intersection
property, since we can always include $q$ among the prescribed
points. Hence $u$ itself is a section.
\end{proof}

\subsection{Multiplication, trace, and residues}\label{sec:mult-trace}
How do we recover $\lambda\in H^1(D)^\vee$ from the section
$u_\lambda$ of $K-D$? We will see that, as in the classical case, we multiply by
$u_\lambda$ and take the trace.

Let $s\in H^0(E)$. Multiplication by $s$ sends $g\in H^0(D)$ to
$g+s\in H^0(D+E)$, since for finite sections the corresponding
effective divisors add. In degree one, we define
\[
 m_s\colon H^1(D)\longrightarrow H^1(D+E),\qquad
               e_x^D\longmapsto s(x)\x e_x^{D+E}.
\]
To check that $m_s$ is well defined, let $\lambda\in H^1(D+E)^\vee$.
Since $u_\lambda\in H^0(K-D-E)$, we have $s+u_\lambda\in H^0(K-D)$.
By Lemma~\ref{lem:scalar}, there is a $\mu\in H^1(D)^\vee$
with $u_\mu=s+u_\lambda$. Thus
\[
 \lambda\bigl(s(x)\x e_x^{D+E}\bigr)
       =s(x)+u_\lambda(x)=\mu(e_x^D).
\]
If we express $\alpha\in H^1(D)$ in two ways as a sum of multiples
of point classes, $\lambda$ takes the value $\mu(\alpha)$ on both
proposed images. Since this holds for every $\lambda$, the images
coincide by separation.

Both products are linear in each argument, as one sees in degree
one by checking on the point classes. The dual of multiplication by $s$ in degree one is
therefore multiplication by $s$ in degree zero, i.e.,
\[
             u_{\lambda\circ m_s}=s+u_\lambda
                    \qquad(\lambda\in H^1(D+E)^\vee).
\]

Since an effective principal divisor is zero, $H^0(0)$ consists
of constants. By Lemma~\ref{lem:scalar}, every linear functional on
$H^1(K)$ takes the same value on all the point classes. By separation,
these classes coincide, so $H^1(K)$ is generated by a single
element $e=e_x^K$.

Define the \emph{trace} $\Tr\colon H^1(K)\to\T$ by $u_{\Tr}\equiv0$.
Since $\Tr(e)=0$, the multiplicative identity of $\T$, we have
$\Tr(a\x e)=a$ for all $a\in\T$. Thus $\Tr$ is an isomorphism
with inverse $a\mapsto a\x e$. In particular, $\Tr(\zero)=\infty$.

Multiplication followed by trace gives the \emph{residue pairing}
\[
   \Res\colon H^1(D)\times H^0(K-D)\longrightarrow\T,\qquad
                 (\alpha,f)\longmapsto\Tr(m_f(\alpha)).
\]
In particular, $\Res(e_x^D,f)=f(x)$. More generally, for a finite
set $A\subseteq\G$ and $a_x\in\T$ we have
\begin{equation}\label{eq:residue}
       \Res(\alpha,f)=\min_{x\in A}\{a_x+f(x)\}\qquad
       \text{if }\alpha=\bigoplus_{x\in A} a_x\x e_x^D.
\end{equation}
We call $a_x+f(x)$ the \emph{local residue} of the principal part
$a_x\x e_x$ paired with $f$. The local residues may depend on the
representative of $\alpha$, but their tropical sum depends only
on $\alpha$ and $f$.

\begin{theorem}[Serre duality]\label{thm:duality}
The residue pairing is perfect. More precisely, the induced maps
\[
 \begin{aligned}
   H^0(K-D)&\xrightarrow{\ \sim\ } H^1(D)^\vee,\qquad
                                f\longmapsto\Res(-,f),\\
   H^1(D)&\xrightarrow{\ \sim\ } H^0(K-D)^\vee,\qquad
                                \alpha\longmapsto\Res(\alpha,-)
 \end{aligned}
\]
are isomorphisms of tropical modules. The first preserves evaluations,
and the second sends $e_x^D$ to $\ev_x$. Thus the first map and the
dual of the second are isomorphisms of evaluation modules on $\G$,
where $\Lambda\in H^0(K-D)^{\vee\vee}$ has value $\Lambda(\ev_x)$
at $x$. In particular, $h^1(D)=h^0(K-D)$.
\end{theorem}
\begin{proof}
Taking $E=K-D$, $s=f$, and $\lambda=\Tr$ in the formula for the
dual of multiplication gives
\[
          u_{\Res(-,f)}=u_{\Tr\circ m_f}=f+u_{\Tr}=f.
\]
Thus the first map is inverse to $\lambda\mapsto u_\lambda$
in Lemma~\ref{lem:scalar} and preserves every evaluation.

Write $\Phi$ for the second map. Since $\lambda=\Res(-,u_\lambda)$
for every $\lambda\in H^1(D)^\vee$, separation gives injectivity of
$\Phi$. Moreover, $\Res(e_x^D,f)=f(x)$ gives $\Phi(e_x^D)=\ev_x$.
If $|K-D|\ne\varnothing$, the evaluations generate the target by
Lemma~\ref{lem:normal}. Otherwise, the target is zero. In either
case, $\Phi$ is surjective.

Finally, for $\Lambda\in H^0(K-D)^{\vee\vee}$ we have
\[
       u_{\Phi^\vee(\Lambda)}(x)
            =\Lambda(\Phi(e_x^D))=\Lambda(\ev_x).
\]
Since $\Phi^\vee$ is an isomorphism, this shows both that the
indicated evaluations make $H^0(K-D)^{\vee\vee}$ an evaluation
module on $\G$ and that $\Phi^\vee$ preserves them.
\end{proof}

Together with Theorem~\ref{thm:dim}, this proves
Theorem~\ref{thm:main}.

If $D'=D+\dv h$, multiplication by $-h$ identifies $H^i(D)$ with
$H^i(D')$ for $i=0,1$, with inverse multiplication by $h$.
Since $K-D'=K-D-\dv h$, the corresponding map on complementary
sections sends $f$ to $f+h$. Thus the translations
$a_x\mapsto a_x-h(x)$ and $f(x)\mapsto f(x)+h(x)$ cancel in
each term of \eqref{eq:residue}. Since pointwise translations preserve
evaluation dimension, both $h^0$ and $h^1$ are invariant under
linear equivalence.

\Needspace{7\baselineskip}
\begin{example}\label{ex:dualinterval}\postdisplaypenalty=10000
In defining $h^1(D)$, does it matter how many points of $\G$
give rise to the same element of $H^1(D)$? We return to the
two graphs in Figure~\ref{fig:tail} to see that it does.

Take $\G=[0,1]$, $p=0$, and $D=K-(p)$. We claim that in $H^1(D)$,
\[
          e_s^D=\big((s-a)\x e_a^D\big)\oplus e_b^D
                        \qquad(0\le a<s<b\le1).
\]
The inequality $\ge$ is the star relation at $s$ with slopes $1$
toward $a$ and $0$ toward $b$. To prove equality, it suffices by
Serre duality to pair both sides with every section $f$ of $(p)$.
This gives precisely the interpolation formula \eqref{eq:interval},
\[
                    f(s)=\min\{s-a+f(a),f(b)\}.
\]
On the left, the residue comes from $s$. On the right, the minimum
is attained only at $b$ if $f\equiv0$, and only at $a$ if $f(t)=t$.

Now attach a circle at $q=1$ as in Example~\ref{ex:lollipop},
again taking $D=K-(p)$ with $K$ the canonical divisor of the
graph in question. The two modules $H^1(D)$ are isomorphic
by Serre duality, since the two modules of global sections of
$(p)$ are isomorphic. Under this identification, every point
of the circle gives the point class of $q$. On the interval, only
$q$ gives this class, since the section $f(t)=t$ separates points.
On the circle, we can avoid any prescribed finite set and still
obtain the same class. Thus the set of distinct point classes is
unchanged, whereas $h^1(D)$ drops from two to one.
\end{example}

By a theorem of Haase, Musiker and Yu \cite[Theorem~6(b),\,(c)]{HMY},
$H^0(D)$ is always finitely generated. What about $H^1(D)$?
On the interval in Example~\ref{ex:dualinterval}, the two endpoint
classes generate $H^1(K-(p))$. The situation changes if we replace
$(p)$ by $2(p)$.

Take $D=K-2(p)$ and write $t$ for the coordinate on $[0,1]$.
The three functions $0,t,2t$ generate $H^0(K-D)=H^0(2(p))$.
Indeed, each finite section is concave with slopes in $\{0,1,2\}$
and is therefore the minimum of the affine extensions of its linear pieces.
In $H^1(D)$, however, no point class is generated by the others.
To see this, suppose $e_s^D=\bigoplus_i a_i\x e_{t_i}^D$.
Pairing with $t$ gives $s=\min_i\{a_i+t_i\}$. Choose $i$ attaining
this minimum. Pairing with the constant function $0$ and with $2t$
gives $a_i\ge0$ and $a_i+2t_i\ge2s$, so $a_i=0$ and $t_i=s$.
Since any finite set of generators would involve only finitely many
point classes, $H^1(D)$ is not finitely generated.

\section{Riemann--Roch}\label{sec:index}

We now prove the index formula outlined in
\S\ref{sec:rrintro}. Fix a loopless model $G=(V,\mathcal E)$
supporting $D$. We make no restriction on the degree of $D$.
Recall from \S\ref{sec:ext} that for a height function
$t\colon V\to\R$, we write $k_e^v(t)$ for the ceiling of the
outgoing slope $(t_w-t_v)/\ell_e$ at $v$ along $e=vw$. Put
\begin{equation}\label{eq:b}
      b_v(D,t)=D(v)+1-\sum_{e\ni v} k_e^v(t),\qquad
      b(D,t)=\sum_{v\in V} b_v(D,t)\,(v).
\end{equation}
By Lemma~\ref{lem:extension}, $t$ extends to a finite section of
$D$ if and only if $b_v(D,t)>0$ at every vertex $v$.

Why add one in \eqref{eq:b}?
At each vertex $v$, the least number of chips
we have to remove to make the extension inequality fail there is
$\max\{b_v(D,t),0\}$. Thus $b(D,t)^+$ is the smallest effective
divisor supported on $V$ that we can subtract from $D$ to make \emph{all} the inequalities
fail for this particular $t$.

We call $t$ \emph{generic} if
$(t_w-t_v)/\ell_e$ is nonintegral on every edge $e=vw$.

\Needspace{8\baselineskip}
\begin{theorem}[Index formula]\label{thm:index}
We have
\[
       h^0(D)=\min_t\deg b(D,t)^+,\qquad
       h^1(D)=\min_t\deg b(D,t)^-,
\]
where $t$ ranges over the set of all generic heights. The two minima are
attained at exactly the same heights. In particular,
\[
                    h^0(D)-h^1(D)=\deg D+1-g.
\]
\end{theorem}

\Needspace{9\baselineskip}
\subsection{Why the two minima occur together}
\begin{lemma}\label{lem:complement}
For every generic height $t$ we have
\begin{equation}\label{eq:index}
       \deg b(D,t)=\deg D+1-g,\qquad b(K-D,-t)=-b(D,t).
\end{equation}
\end{lemma}
\begin{proof}
For $s\notin\Z$ we have $\ceil{s}+\ceil{-s}=1$. Hence for each
edge $e=vw$ we have $k_e^v(t)+k_e^w(t)=1$. Summing the coefficients
$b_v(D,t)$ over all vertices therefore gives
\[
             \deg b(D,t)=\deg D+|V|-|\mathcal E|=\deg D+1-g.
\]
At a fixed vertex $v$, replacing $t$ by $-t$ replaces every
$k_e^v(t)$ by $1-k_e^v(t)$. This is the same complementary integer
that occurred in \eqref{eq:scalarcut}. Since $K(v)=\val(v)-2$, we get
\[
 b_v(K-D,-t)=\val(v)-1-D(v)-\sum_{e\ni v}\bigl(1-k_e^v(t)\bigr)
             =-b_v(D,t). \qedhere
\]
\end{proof}

Thus $\deg b(D,t)^+-\deg b(D,t)^-$ is independent of the generic height $t$, so
the two degrees are minimized at the same heights. Moreover,
the formula for $h^0$ applied to $K-D$ gives the formula for
$h^1$ by Serre duality and the second identity in \eqref{eq:index}.
It remains to prove that $h^0(D)=\min_t\deg b(D,t)^+$.

\subsection{When is a linear system empty?}
If $|D|$ is empty, then for each height $t$ at least one of the
inequalities $b_v(D,t)>0$ fails. We return to the question raised in
\S\ref{sec:rrintro}: can we make them \emph{all} fail at once?

\begin{lemma}\label{lem:alt}
We have $|D|=\varnothing$ if and only if there is a generic $t$
with $b(D,t)\le0$.
\end{lemma}
\begin{proof}
Suppose $x\in\R^V$ extends to a finite section of $D$. For any
$t$, choose $v$ minimizing $x_v-t_v$. Then $x_w-x_v\ge t_w-t_v$
for every neighbor $w$, and thus $0<b_v(D,x)\le b_v(D,t)$.
Hence no $t$ satisfies $b(D,t)\le0$.

Conversely, suppose $|D|=\varnothing$. For each vertex $v$, put
\[
 U_v=\{t\in\R^V:b_v(D,t)\le0\}
     =\Bigl\{t\in\R^V:\sum_{e\ni v} k_e^v(t)>D(v)\Bigr\}.
\]
By Lemma~\ref{lem:extension}, the $U_v$ cover $\R^V$. Each $U_v$
is open, since a sufficiently small perturbation cannot decrease
any of the ceilings. Increasing any height other than $t_v$
preserves membership in $U_v$.

By Lemma~\ref{lem:monotone}, the set
\[
 \mathcal A=\{t\in\R_{\ge0}^V:b_v(D,t)\le0
                    \text{ whenever }t_v>0\}
\]
is unbounded and closed under coordinatewise maxima.
Since $V$ is finite, at least one coordinate is unbounded on
$\mathcal A$. We claim that \emph{every} coordinate is unbounded there.
Indeed, suppose $t_w$ is unbounded and let
$e_0=vw$ be an edge. Given $R>0$, choose $t\in\mathcal A$ with
$t_w$ sufficiently large. If $t_v<R$, raise $t_v$ to $R$. The
resulting height belongs to $U_v$, since the term for $e_0$ can be
made arbitrarily large and each other term is bounded below by
$\lceil-R/\ell_e\rceil$. This change preserves membership in
$U_u$ for $u\ne v$, so the new height is still in $\mathcal A$.
The claim follows by connectedness.

For each $v$, choose a member of $\mathcal A$ positive at $v$,
and let $t$ be their coordinatewise maximum. Then $t\in\mathcal A$
and all its coordinates are positive, so $t$ belongs to every
$U_v$. Perturbing $t$ slightly along a direction with distinct
coordinates gives a generic height with the same property.
\end{proof}

This gives a second proof of Lemma~\ref{lem:selection} for complete
linear systems. Indeed, for a nonzero
test divisor $E$, choose a loopless model supporting $D$ and $E$.
Apply Lemma~\ref{lem:alt} to $D-E$ to obtain $t$ with $b(D,t)\le E$.
For a finite section $f$ of $D$, put $x=f|_V$. At every vertex $v$
minimizing $x_v-t_v$, the slope bound in the proof of
Lemma~\ref{lem:extension} and the same comparison as above give
\[
            1+(D+\dv f)(v)\le b_v(D,x)\le b_v(D,t)\le E(v).
\]
In particular, all minimizers lie in $\supp E$, so restricting $t$
to $\supp E$ gives the desired numbers.

Applying Lemma~\ref{lem:alt} first to $D$ and then to $K-D$,
and using $b(K-D,-t)=-b(D,t)$, we obtain for \emph{every} divisor $D$
\[
 \begin{aligned}
 |D|=\varnothing&\quad\Longleftrightarrow\quad b(D,t)\le0
                         \quad\text{for some generic }t,\\
 |K-D|=\varnothing&\quad\Longleftrightarrow\quad b(D,t)\ge0
                         \quad\text{for some generic }t.
 \end{aligned}
\]
In the special case where $D$ has degree $g-1$, $\deg b(D,t)=0$,
so either inequality forces $b(D,t)=0$. Thus $|D|=\varnothing$
if and only if $|K-D|=\varnothing$, which is the symmetry one finds in
\cite[Theorem~2.2, (RR2)]{BN}. In every other degree, the equations
$b_v(D,t)=0$ cannot all hold for a generic $t$. Theorem~\ref{thm:index} tells us
how small we can make the degrees of the positive and negative
parts of $b(D,t)$ simultaneously.

\subsection{Subdivision}
We will need to subdivide $G$ to accommodate a test divisor.
For the application to rank-determining sets below, we allow
$D$ itself to have support in the interiors of the edges of $G$.

\begin{lemma}\label{lem:erase}
Let $G'$ be a subdivision of a loopless model $G$ with vertex
set $V$, and suppose $G'$ supports $D$. Given a generic height $t$
on $G'$, there is a generic height $u$ on $G'$ such that
\[
       \supp b_{G'}(D,u)\subseteq V,\qquad
       \deg b_{G'}(D,u)^+\le\deg b_{G'}(D,t)^+,
\]
where the subscript indicates the model used in \eqref{eq:b}.
If $G$ supports $D$, we can take $u$ such that $u|_V$ is generic
on $G$ and $b_G(D,u|_V)=b_{G'}(D,u)$.
\end{lemma}
\begin{proof}
Orient an edge of $G$ from $v$ to $w$, and write
$v=x_0,x_1,\ldots,x_n=w$ for its successive vertices in $G'$.
Let $\ell_i$ be the length of the $i$th subedge and put
$s_i=(t_{x_i}-t_{x_{i-1}})/\ell_i$.
If $D$ is supported on $V$, the idea is simply to replace the
slopes by their weighted average. In general, we first subtract
the cumulative coefficients of $D$ along the edge. Put
\[
        S_i=\sum_{j=1}^{i-1}D(x_j),\qquad a_i=\ceil{s_i-S_i}.
\]
The point of this adjustment is that for $1\le i<n$ we have
\[
 b_{G'}(D,t)(x_i)=D(x_i)+\ceil{s_i}-\ceil{s_{i+1}}=a_i-a_{i+1}.
\]
Let $m$ be the weighted average of the adjusted slopes, so
\[
       m=\frac{\sum_i\ell_i(s_i-S_i)}{\sum_i\ell_i}
        =\frac{t_w-t_v-\sum_i\ell_i S_i}{\sum_i\ell_i}.
\]
We may assume that $m$ is nonintegral on every edge of $G$.
Indeed, since $v\ne w$, a small perturbation of the heights on
$V$ in a direction with distinct coordinates achieves this without
changing any of the ceilings on $G'$.

Replace $s_i$ by $m+S_i$. This preserves the (possibly perturbed)
endpoint heights, since $\sum_i\ell_i(m+S_i)=t_w-t_v$.
The new slopes are nonintegral
and all the adjusted ceilings are equal to $c=\ceil m$. Thus the
coefficients at the interior vertices vanish. The contributions
of this edge to the coefficients at $v,w$ change by $a_1-c$ and
$c-a_n$, respectively.
Since $\min_i a_i\le c\le\max_i a_i$, we have
\[
       (a_1-c)^++(c-a_n)^+\le\sum_{i=1}^{n-1}(a_i-a_{i+1})^+.
\]
Indeed, if $c$ does not already occur in the list of $a_i$'s,
insert it between two consecutive terms lying on opposite sides
of $c$. This leaves the right side unchanged. Now telescope on
either side of $c$.

The right side is precisely the positive mass lost in the interior
of the edge. At an old vertex, the increase in the positive part
is at most the sum of the positive changes from the incident edges.
Summing over the edges therefore gives the desired inequality for
the new height $u$. If $G$ supports $D$, all $S_i$ are
zero, so the new slope is constant along each edge of $G$, proving
the last assertion.
\end{proof}

\Needspace{15\baselineskip}
\subsection{Computing the index}
\begin{proof}[Proof of Theorem~\ref{thm:index}]
Return to a loopless model $G$ supporting $D$. For any generic
$t$, put $E=b(D,t)^+$. Then $b(D-E,t)=b(D,t)-E\le0$, so $E$
is a test divisor for $D$ by Lemma~\ref{lem:alt}. Thus
$\deg b(D,t)^+\ge r(D)+1=h^0(D)$.

Conversely, choose a test divisor $E$ of degree $h^0(D)$ and
subdivide $G$ to obtain a model $G'$ supporting $E$. Applying
Lemma~\ref{lem:alt} to $D-E$ on $G'$ gives a generic height $t'$
with $b_{G'}(D,t')\le E$. By Lemma~\ref{lem:erase}, there is a
generic height $t$ on $G$ for which
\[
            \deg b_G(D,t)^+\le\deg b_{G'}(D,t')^+\le\deg E=h^0(D).
\]
\looseness=-1
This proves the formula for $h^0(D)$, and Lemma~\ref{lem:complement}
and Serre duality give the remaining assertions.
\end{proof}

Since $h^0(D)=r(D)+1$ and $h^1(D)=r(K-D)+1$, we recover the
Riemann--Roch formula \eqref{eq:rr}.

\subsection{Rank-determining sets}
Following Luo, we call a subset $A$ of $\G$ \emph{rank-determining}
if for every divisor $D$ on $\G$, the minimum in \eqref{eq:test}
can be attained by a test divisor supported on $A$.

We have just seen that the vertices of a loopless model suffice
for computing the rank of a divisor supported on the vertices.
What if the divisor is supported elsewhere? This is where the
extra generality of Lemma~\ref{lem:erase} comes in.

\begin{theorem}[Luo {\cite[Theorem~1.5]{Luo}}]\label{thm:vertices}
The vertex set of any loopless model of $\G$ is rank-determining.
\end{theorem}
\begin{proof}
\looseness=-1
Let $V$ be the vertex set of such a model $G$, and let $D$ be
any divisor on $\G$. Choose a subdivision $G'$ supporting $D$.
By Lemma~\ref{lem:erase}, we can choose a minimizing height $t$
in Theorem~\ref{thm:index} on $G'$ with
$\supp b_{G'}(D,t)\subseteq V$. But then $b_{G'}(D,t)^+$ is a
test divisor for $D$ of minimum degree supported on $V$.
\end{proof}

In fact, the negative part of the very same divisor is a test
divisor of minimum degree for $K-D$, also supported on $V$.
We have the following strengthening of Luo's theorem.

\begin{theorem}[Complementary test divisors]\label{thm:partners}
Let $E$ be any test divisor of minimum degree for $D$, and let
$A\subseteq\G$ be rank-determining. There is a test divisor $F$
of minimum degree for $K-D$, supported on $A$ and disjoint from
$E$, such that
\[
              \deg(D-E+F)=g-1,\qquad |D-E+F|=\varnothing.
\]
Moreover, on any loopless model supporting $D,E,F$, there is a
generic height $t$ for which
\[
                    b(D,t)^+=E,\qquad b(D,t)^-=F.
\]
\end{theorem}
\begin{proof}
The trick is to choose $F$ to be a test divisor of minimum
degree for $K-D+E$ supported on $A$. Since $|D-E|=\varnothing$
and $\deg E=h^0(D)$, Riemann--Roch gives
\[
       \deg F=h^0(K-D+E)=g-1-\deg D+\deg E=h^1(D).
\]
Since $|K-D+E-F|=\varnothing$, we also have $|K-D-F|=\varnothing$.
Thus $F$ is a test divisor of minimum degree for $K-D$.

Put $\nu=D-E+F$. Since $\deg\nu=g-1$ and $|K-\nu|=\varnothing$,
Riemann--Roch gives $|\nu|=\varnothing$. If $p$ belonged to the
supports of both $E$ and $F$, then $D-(E-(p))\le\nu$, so $E-(p)$
would be a test divisor for $D$, contrary to the minimality of $E$.

Now fix a loopless model supporting $D,E,F$. By Lemma~\ref{lem:alt},
there is a generic height $t$ with $b(\nu,t)\le0$. This divisor
has degree zero by Lemma~\ref{lem:complement}, so it vanishes.
Thus $b(D,t)=E-F$, and the result follows since $E$ and $F$
have disjoint supports.
\end{proof}

Note that $E$ need not be supported on $A$. If we take $A=V$ and
prescribe $E$ on $V$, a single height on any subdivision supporting
$D$ realizes both $E$ and $F$. By symmetry, we could equally well
have prescribed $F$.

\Needspace{16\baselineskip}
\section{Related work}\label{sec:related}

\subsection*{Linear systems and duality}
Yoshitomi's example \cite[Example~6.5]{Y} uses
divisors of degree two on a circle and a theta graph. The circle
with a tail in Example~\ref{ex:lollipop} occurs in \cite[Example~4.3 and
Fig.~6]{BJ}, with the linearly equivalent divisor $(q)$.
The difficulty of recovering $r(D)$ from a notion of dimension
for $R(D)$ was pointed out in \cite[p.~377, footnote~4]{BJ}.
Theorem~\ref{thm:dim} shows that remembering the point evaluations
suffices to overcome this difficulty.

Folinsbee and Friedman \cite{FF} give an Euler characteristic
interpretation of numerical Riemann functions, including the
Baker--Norine rank plus one, using virtual diagrams of vector
spaces. They also prove duality results for diagrams.
Karwa and Rabinoff \cite{KR} have proposed an approach
in which one equips the metric graph with a sheaf of algebras
over a non-Archimedean field.\footnote{There appears to be a gap in their arguments, however.} 
Our starting point is the tropical
module of global sections of $D$ with its point evaluations.

Gathmann and Kerber \cite[Lemma~1.8]{GK} gave a bound for
the slopes of a rational function in terms of the number of
poles, counted with multiplicity, and the combinatorial type
of the graph. Haase, Musiker and Yu \cite[Lemma~7]{HMY}
obtained the sharper bound in Lemma~\ref{lem:compact}
for effective divisors. The general case follows at once
from the inclusion $R(D)\subseteq R(D^+)$.

Lemma~\ref{lem:normal} is closely related to the idempotent Riesz
representation theorem. Compare Cohen, Gaubert and Quadrat
\cite[Corollary~39]{CGQ} for continuous forms on
complete semimodules over complete reflexive idempotent semirings. Amini \cite[\S5.3,
proof of Theorem~26(2)]{A}
uses the corresponding max-plus formula in coordinates for the
reduced linear system. 

\begin{samepage}
For a nonzero finitely generated submodule $M\subseteq R(D)$,
$r_{\rm ind}(M)$ is one more than the topological dimension of
the subsystem $|M|:=\{D+\dv f:f\in M,\ f\ne\infty\}\subseteq|D|$.
See Amini, Gaubert and Gierczak \cite[Theorem~1.1 and the discussion
following it]{AGG} and Chang et al.\ \cite[Proposition~3.6]{CD}.\par
\end{samepage}

For $D$ supported on the vertices, the rational function $f_t$ in Lemma~\ref{lem:extension}
is the admissible extension of $t$ in the sense of Amini and
Esteves \cite[Theorem~5.5 and Definition~5.6]{AE}. For arbitrary
$D$, the correction term $\sum_i\ell_i S_i$ in Lemma~\ref{lem:erase}
is their twister $\tau^D(e)$, and $-\ceil m$ is the corresponding
incoming twisted integer slope \cite[\S\S5.3--5.4]{AE}.

\subsection*{Principal parts}
Serre describes $H^1(X,L)$ using Weil's repartitions
\cite[Chap.~II, \S5, Proposition~3]{SerrePP}. A repartition assigns
to each point $x$ a rational section of $L$ which is regular at $x$ for all
but finitely many $x$. Modulo families which are regular at every point,
we are left with the principal parts. Quotienting further by
the diagonal image of the rational sections gives $H^1(X,L)$.

The star relation \eqref{eq:star} is a variant of the bend
relations of Giansiracusa and Giansiracusa
\cite[Definition~5.1.1]{GGPP}. Here we delete only the term at
the center. Compare also \cite[Definition~4.3.1 and Remark~4.3.3]{GGmat},
where the same authors use bend relations to present a module
whose dual is the tropical linear space of a valuated matroid.

For a congruence $C$ on a finite free tropical module $\T^n$, the
separated quotient of $\T^n/C$ has a topological interpretation.
By the bipolar theorem of Gaubert and Katz \cite[Theorem~10 and
the corollary following it]{GaK}, one obtains it by replacing $C$
by the smallest congruence containing $C$ that is closed in
$\T^n\times\T^n$ for the usual product topology.

\subsection*{Tropical independence}
Our original proof of the selection lemma, inspired in part by
Jensen and Payne's discussion of tropical independence
\cite[\S1.2]{JP}, used the Knaster--Kuratowski--Mazurkiewicz
lemma \cite{KKM}. Farkas, Jensen and Payne
\cite[Theorem~1.6 and \S2.5]{FJP} use the latter lemma to show that
if $f_1,\ldots,f_k$ are tropically independent, one can add a
constant to each $f_i$ so that each attains the minimum uniquely
somewhere. We used the easy converse in the proof of
Proposition~\ref{prop:series}.

Here is another proof of their result. Let $U_i$ consist of those
$t\in\R^k$ for which $f_i+t_i$ is uniquely minimal somewhere on
$\G$. These sets are open and cover $\R^k$ by tropical independence.
Increasing $t_j$ for $j\ne i$ preserves membership in $U_i$.
By Lemma~\ref{lem:monotone}, choose
$t\in\mathcal A$ with $t_i>\max_{a,b}\|f_a-f_b\|_\infty$ for some
$i$. Since $t_i>0$, we have $t\in U_i$. At a point $x$ where
$f_i+t_i$ is uniquely minimal, we have
$t_j>t_i+f_i(x)-f_j(x)>0$ for all $j\ne i$. Thus $t$ belongs to
every $U_j$.

\subsection*{Riemann--Roch}
For an index formula involving graded modules associated to
permissible $C^\infty$-divisors on tropical curves, see Tsutsui
\cite[Theorem~1.3]{Ts}.

To compare with earlier proofs, put $\nu_t=D-b(D,t)$ for generic
$t$ on a loopless model supporting $D$. By \eqref{eq:b} and
\eqref{eq:index}, $\nu_t$ is independent of $D$, has degree $g-1$,
and satisfies $\nu_{-t}=K-\nu_t$. Since $b(D,t)=D-\nu_t$,
Lemma~\ref{lem:alt} says that $|D|=\varnothing$ if and only if
$D\le\nu_t$ for some $t$. In degree $g-1$, this forces equality,
so the $\nu_t$ are precisely the divisors of degree $g-1$ supported
on $V$ with empty linear system. Thus Theorem~\ref{thm:index} gives
\[
       r(D)+1=\min_{\deg\nu=g-1,\ |\nu|=\varnothing}\deg(D-\nu)^+ .
\]
We may take the minimum over $\nu$ supported on $V$. Subdividing
to include $\supp\nu$ shows that allowing arbitrary $\nu$ cannot
lower the minimum.
As in \cite[Lemma~2.7]{BN} and \cite[equation~(5)]{HKN}, the degree
restriction is on $\nu$ alone. The minimum over $D'\sim D$ in those
formulas can be absorbed by replacing $\nu$ by $\nu+D-D'$.
Here $t\mapsto-t$ induces the involution $\nu\mapsto K-\nu$
used in the proof of \cite[Theorem~2.2]{BN}.
For a related argument using acyclic orientations, see
\cite[Lemma~7.9]{MZ}. The use of a test divisor of least degree is
closely related to the argument in \cite[Proposition~3.13]{AB}.

Hladk\'y, Kr\'al' and Norine \cite[Theorem~1.7]{HKN} give another
proof of Theorem~\ref{thm:vertices}. In their notation, the positive and
negative parts of $D'-\nu_P$ implicitly give a pair of
complementary test divisors supported on the vertices.
Theorem~\ref{thm:partners} allows us to prescribe one member
of the pair. See also
\cite[Theorem~18 and Remark~19(1)]{A} for Luo's criterion involving
cuts into two or more components of genus zero and its relation
to Theorem~\ref{thm:vertices}.

\subsection*{Finite graphs}
Let $G=(V,\mathcal E)$ be a finite connected loopless graph with
at least one edge and $\G$ its unit-length realization. For a divisor
$D$ supported on the vertices, a finite section of $D$ on $G$
is a function $a:V\to\Z$ with $D+\dv_G a\ge0$, where
$(\dv_G a)(v)=\sum_{e=vw}(a_v-a_w)$. Define $r_G(D)$ by
\eqref{eq:test} using only vertex divisors and such sections.

We claim that $r_G(D)=r_\G(D)$ \cite[Theorem~1.3]{HKN}.
By Theorem~\ref{thm:vertices}, it suffices to show that for every
effective divisor $E$ supported on $V$, $D-E$ has a finite section
on $G$ if and only if it has one on $\G$. A finite section on
$G$ extends by linear interpolation. Conversely, if $t$ is the
restriction to $V$ of a finite section on $\G$, then $\lfloor t\rfloor$
is a section on $G$ by Lemma~\ref{lem:extension}, since
$\lfloor t_w\rfloor-\lfloor t_v\rfloor\le\ceil{t_w-t_v}$.

Since $G$ and $\G$ have the same genus and canonical divisor,
applying this equality to $D$ and $K-D$ in \eqref{eq:rr} gives
the Riemann--Roch theorem for finite graphs \cite[Theorem~1.12]{BN}.
For the graph with one vertex $v$ and no edges, the result follows
at once from $K=-2(v)$ and $r_G(d(v))+1=\max\{d+1,0\}$.

When all edge lengths are one, $\nu_t$ also has a simple interpretation.
For generic $t$, write $t=a+u$ with $a=\lfloor t\rfloor$, and
orient each edge from larger to smaller fractional part $u_v$.
The resulting orientation $\mathcal O$ is acyclic. Since
$\ceil{t_w-t_v}=a_w-a_v+\mathbf{1}_{u_w>u_v}$, we have
\[
         \nu_t(v)=\operatorname{indeg}_{\mathcal O}(v)-1
                       -(\dv_G a)(v).
\]
Conversely, any acyclic orientation arises by choosing the $u_v$
in $[0,1)$ in a compatible order. Thus the $\nu_t$ are precisely
the divisors linearly equivalent on $G$ to those associated with
acyclic orientations in \cite[\S3]{BN}.

\Needspace{7\baselineskip}
\appendix
\section{Principal parts on stars}\label{sec:localpp}

Classically, $H^0(X,L)$ and $H^1(X,L)$ are the kernel and cokernel
of the map taking a global meromorphic section to its principal parts.
On a metric graph, we can recover $H^0(D)$ and $H^1(D)$ from the
same pairs of linear maps on stars.

\subsection{Taking a principal part}
Fix an admissible star $S$ with center $v$. Consider finite continuous
piecewise linear functions $f$ on $S$ with integral slopes, concave
on each arm, with at worst a simple pole at $v$ relative to $D$.
We impose no conditions at the outer endpoints. Define
\[
 \pi(f)=
 \begin{cases}
 f(v)&\text{if $f$ has a simple pole at $v$,}\\
 \infty&\text{if $f$ is regular at $v$.}
 \end{cases}
\]
Taking principal parts is not linear. For instance, on $[-1,1]$
with $v=0$ and $D=0$, the functions $\max(0,t)$ and $\max(0,-t)$
each have a simple pole at $0$, but their minimum is constant.

To obtain a linear map, we keep track of both $f$ and $\pi(f)$.
Let $\mathcal M_D(S)$ be the submodule of $\T^S\times\T$ generated
by the pairs $(f,\pi(f))$. Since $\pi(f+c)=\pi(f)+c$ for $c\in\R$,
we can absorb finite scalars into the functions. Thus a nonzero
element $(f,a)$ is a sum of pairs $(f_j,\pi(f_j))$, with
$f=\min_j f_j$ and $a=\min_j\pi(f_j)$. In particular, $a$ need
not equal $\pi(f)$. In our example, adding the pairs for the two
simple poles gives $(0,0)$, whereas the pair for their minimum is
$(0,\infty)$.

Write $\mathcal R_D(S)$ for the functions $f$ with $\pi(f)=\infty$,
together with the zero section $\infty$. The maps
\[
 \mathcal R_D(S)\xrightarrow{\ i\ }\mathcal M_D(S)
       \xrightarrow{\ \rho\ }\T,\qquad
 i(h)=(h,\infty),\qquad \rho(f,a)=a
\]
form a \emph{kernel--cokernel pair}. That is, $i(\mathcal R_D(S))=\rho^{-1}(\infty)$,
and every linear map on $\mathcal M_D(S)$ vanishing on the image of
$i$ factors uniquely through $\rho$. The first assertion follows
since a minimum of scalars is $\infty$ only if every term is $\infty$,
and a minimum of regular functions is regular.

For the second assertion, choose a function $f_0$ with $f_0(v)=0$,
affine on the arms with integral slopes summing to $D(v)+1$.
Then $p=(f_0,0)$ satisfies $\rho(a\x p)=a$ for every $a\in\T$.
Suppose $\lambda\colon\mathcal M_D(S)\to N$ is linear and vanishes
on the image of $i$. Given $(f,a)$, choose $h$ affine on the arms
with integral slopes summing to $D(v)$, and translate it below both
$f$ and $a+f_0$. Then
\[
          (f,a)\oplus i(h)=(h,a)=(a\x p)\oplus i(h).
\]
Hence $\lambda(f,a)=a\x\lambda(p)$, giving the desired factorization.
It is unique since $\rho$ is surjective.

\subsection{Equalizers and coequalizers}
Recall that $F=\bigoplus_{x\in\G}\T e_x$ is the free tropical module
on $\G$. Among pairs $(f,a)\in\mathcal M_D(S)$, the equation $a\x e_v=\zero$
in $F$ picks out precisely those in $i(\mathcal R_D(S))$. But imposing
this relation for every pair on every star would kill every $e_v$,
since at any $v$ we can take a simple pole with $f(v)=0$.

What happens if we add the same terms to both sides? For a simple pole
$f$ which is affine on each arm, multiply \eqref{eq:star} by $f(v)$. On both sides,
the coefficient at $w_i$ is $f(v)+\ell_i n_i=f(w_i)$. The extra term
on the left is $\pi(f)\x e_v$. This suggests defining linear maps
$d_S^-,d_S^+\colon\mathcal M_D(S)\to F$ by
\begin{equation}\label{eq:ppdelete}
 d_S^-(f,a)=\bigoplus_i f(w_i)\x e_{w_i},\qquad
 d_S^+(f,a)=d_S^-(f,a)\oplus a\x e_v.
\end{equation}
Thus $d_S^-$ records only the endpoint values and $d_S^+$ records
the principal part as well. 

\begin{prop}\label{prop:diagram}
On each admissible star, the equalizer of $d_S^-$ and $d_S^+$ is $i(\mathcal R_D(S))$.
Gluing these regular functions gives $H^0(D)$. The simultaneous
coequalizer of the pairs \eqref{eq:ppdelete} over all admissible stars
in the category of separated tropical modules is $H^1(D)$.
\end{prop}
\begin{proof}
We use linear maps as morphisms. Coordinate projections separate
points of $\mathcal M_D(S)$ and of $F$. The \emph{equalizer} is
the submodule on which the maps agree, which we have just seen is
$i(\mathcal R_D(S))$.

\looseness=-1
A family of regular functions on the stars agreeing on their
overlaps determines a unique function $u\colon\G\to\T$. Since
the interiors of the stars cover $\G$ and $\G$ is connected,
$u$ is either identically $\infty$ or everywhere finite. In the
latter case, taking a finite subcover by compactness shows that
$u$ is continuous and piecewise linear with integral slopes.
Taking each point in turn as the center of a star shows that $u$
is regular everywhere.
Conversely, every global section of $D$ restricts to such a family.

\Needspace{5\baselineskip}
For the \emph{simultaneous coequalizer} we seek a linear map
$q\colon F\to N$ to a separated module with $q\circ d_S^-=q\circ d_S^+$
for every $S$, through which every other such map factors uniquely.
We impose the equalities in $F$ and then pass to the separated quotient.

We claim that the quotient before separation is $Q(D)$. By linearity
it suffices to impose the equalities on the generators $(f,\pi(f))$.
For regular $f$, the maps already agree. For a simple pole, normalize
$f(v)=0$ by translation. If $f$ is affine on each arm, the equality
is exactly \eqref{eq:star}. In general, writing $n_i$ for the initial
outgoing slopes, we have $f(w_i)\le\ell_i n_i$ by concavity.
Thus in $Q(D)$ we have
\[
             e_v\ge L_n\ge\bigoplus_i f(w_i)\x e_{w_i}. \qedhere
\]
\end{proof}

The coequalizer description of $H^1(K-D)$ gives another proof of
the gluing assertion in Proposition~\ref{prop:diagram}.
Let $u\colon\G\to\T$ be the function determined by a compatible
family of regular functions on the stars for $D$. We claim that
the linear functional $\lambda\colon F\to\T$ sending $e_x$ to $u(x)$
satisfies $\lambda\circ d_S^-=\lambda\circ d_S^+$ for every
admissible star $S$, where we now take the maps \eqref{eq:ppdelete}
for $K-D$.

Indeed, the admissible stars for $D$ and $K-D$ are the same,
since $K$ vanishes in the interior of each arm. On a generator
$(f,\pi(f))$ with $f$ regular relative to $K-D$, the two maps
already agree. If $f$ has a simple pole at $v$, we need to show that
\[
             f(v)+u(v)\ge\min_i\{f(w_i)+u(w_i)\}.
\]
If $u(v)=\infty$, this is clear. Otherwise, $u$ is finite on $S$.
At $v$, the outgoing slopes of $f+u$ sum to at most
$(K-D)(v)+1+D(v)=\val(v)-1$. Since the slopes are integers,
one is nonpositive. Concavity on that arm gives the inequality,
and the claim follows by linearity.

Since $\T$ is separated, $\lambda$ induces a linear functional
$\bar\lambda$ on $H^1(K-D)$ with $\bar\lambda(e_x^{K-D})=u(x)$
for every $x\in\G$. By Lemma~\ref{lem:scalar}, $u$ is a global
section of $D$.

\subsection{Sheaf cohomology}

Let $\mathcal O_D$ be the sheaf of tropical modules on $\G$ whose
sections on a connected open set are $\infty$ and the continuous,
locally piecewise linear functions $f$ with integral slopes satisfying
$D+\dv f\ge0$. Thus $\mathcal O_D(\G)=H^0(D)$.

For an open set $U\subseteq\G$, let $P_D(U)$ be the separated
quotient obtained by restricting the presentation of $Q(D)$ in
Definition~\ref{def:star} to points and admissible stars in $U$.
Then $P_D(U)$ is covariant in $U$ and $P_D(\G)=H^1(D)$.
It is natural to think of $P_D(U)$ as $H^1_c(U,\mathcal O_D)$,
the first cohomology module of $\mathcal O_D$ with compact support in $U$.

What should take the place of the long exact sequence in
cohomology? Consider, for example, the inclusion
$\mathcal O_0\hookrightarrow\mathcal O_D$ for $D=(p)$ on the
two graphs in Figure~\ref{fig:tail}. In both cases there are
nonconstant global sections of $D$. In fact, the inclusions
$H^0(0)\hookrightarrow H^0(D)$ are isomorphic as maps of
tropical modules. But on the interval, $h^0$ increases by one,
whereas on the circle with a tail $h^0$ is unchanged and $h^1$
decreases by one. Indeed, on the latter graph $K=(q)-(p)=\dv f_1$
in the notation of Example~\ref{ex:lollipop}, so Serre duality
gives $h^1(0)=1$ and $h^1(D)=0$.

Moreover, in neither case is $H^0(0)$ the kernel of a linear
map on $H^0(D)$. Indeed, every finite global section $f$ of $D$
is bounded below by a constant $c$. Since $f\oplus c=c$, any
linear map vanishing on the constants must vanish on $f$ as well.

Write $\chi(D)=h^0(D)-h^1(D)$. One would like to deduce from a
tropical analogue of the long exact sequence associated to
$\mathcal O_D\hookrightarrow\mathcal O_{D+(p)}$ that
\[
                    \chi(D+(p))=\chi(D)+1.
\]
Together with Serre duality, this would prove Riemann--Roch.
Indeed, adding and subtracting points gives $\chi(D)=\chi(0)+\deg D$.
Since $\chi(K)=-\chi(0)$ and $\deg K=2g-2$, we get $\chi(0)=1-g$.

It would also be interesting to extend the constructions of
this paper to higher-dimensional tropical manifolds, beginning
with tropical surfaces.

\end{document}